\documentclass[10pt,reqno]{amsart}
\usepackage[T1]{fontenc}
\usepackage{tikz}
\usepackage{amsmath,amssymb,amsthm,mathtools}
\usepackage{lmodern}
\usepackage[expansion=false]{microtype}
\usepackage[hidelinks,hypertexnames=false]{hyperref}
\makeatletter
\g@addto@macro\normalsize{%
  \setlength{\abovedisplayskip}{9pt plus 2pt minus 1pt}%
  \setlength{\belowdisplayskip}{10pt plus 2pt minus 1pt}%
  \setlength{\abovedisplayshortskip}{4pt plus 1pt}%
  \setlength{\belowdisplayshortskip}{6pt plus 1pt}%
  \setlength{\jot}{5pt}}
\makeatother
\AtBeginDocument{\setlength{\parskip}{3pt plus 1pt minus .5pt}}
\newtheoremstyle{paperresult}{12pt plus 2pt minus 1pt}{9pt plus 2pt minus 1pt}
  {\itshape}{}{\bfseries}{.}{.5em}{}
\theoremstyle{paperresult}
\newtheorem{theorem}{Theorem}[section]
\newtheorem{lemma}[theorem]{Lemma}
\newtheorem*{conjecture}{P\'olya's conjecture for Neumann eigenvalues}
\newtheorem*{question}{Poliquin and Roy-Fortin's problem for unions of disks}
\numberwithin{equation}{section}
\newcommand{\R}{\mathbb R}
\newcommand{\Om}{\Omega}
\newcommand{\Tr}{\operatorname{Tr}}
\newcommand{\dd}{\,\mathrm d}
\newcommand{\ii}{\mathrm i}
\newcommand{\ee}{\mathrm e}
\newcommand{\E}{\mathbb E}
\makeatletter
\@ifundefined{subjclassname@2020}{%
  \@namedef{subjclassname@2020}{\textup{2020} Mathematics Subject Classification}%
}{}
\makeatother

\hypersetup{pdftitle={On P\'olya's Conjecture and the Optimization of Neumann Eigenvalues},
  pdfauthor={Zhengchao Ji},
  pdfsubject={Neumann eigenvalue bounds and spectral optimization at fixed volume}}
\title[P\'olya's Conjecture and Neumann Eigenvalue Optimization]
{On P\'olya's Conjecture and the Optimization\\ of Neumann Eigenvalues}
\DeclareRobustCommand{\authoraffiliation}{%
  Department of Mathematics, China Jiliang University\\
  Hangzhou 310018, People's Republic of China\\
  E-mail: \href{mailto:jizhengchao@zju.edu.cn}{jizhengchao@zju.edu.cn}}
\author[Zhengchao Ji]{Zhengchao Ji\\\authoraffiliation}
\date{}
\begin{document}
\begin{abstract}
We study the Neumann eigenvalues $0=\mu_0\le\mu_1\le\cdots$ of the Laplacian on nonempty bounded open sets $\Om\subset\R^n$ for which the embedding $H^1(\Om)\hookrightarrow L^2(\Om)$ is compact. First, we prove the strict P\'olya inequality for every such open set in dimension $n\ge6$ and every integer $k$ satisfying
\[
 1\le k\le\frac{1.7n-3.5}{n^2}(0.5175n)^{n/2}.
\]
Second, we show that in every dimension $n\ge2$, $k=3$ is the first index at which finite disjoint unions of balls cease to maximize $\mu_k$ at fixed volume.
More precisely, we construct a bounded connected Lipschitz domain whose $\mu_3$ exceeds that of every finite disjoint union of balls of the same volume.
In the plane, this confirms Bucur's prediction.
\end{abstract}
\maketitle

\section{Introduction}
Let $\Om\subset\R^n$ be a nonempty bounded open set such that the embedding $H^1(\Om)\hookrightarrow L^2(\Om)$ is compact. The Neumann Laplacian on $\Om$ is the self-adjoint operator in $L^2(\Om)$ associated with the quadratic form
\[
 u\longmapsto\int_\Om|\nabla u|^2\dd x,\qquad u\in H^1(\Om).
\]
The compactness of the embedding is equivalent to discreteness of the Neumann spectrum. We list the eigenvalues with multiplicity as
\[
 0=\mu_0(\Om)\le\mu_1(\Om)\le\mu_2(\Om)\le\cdots\longrightarrow\infty.
\]
The multiplicity of zero equals the number of connected components of $\Om$. We write $\mu_j$ for $\mu_j(\Om)$ when the set is clear.

Let $B$ denote the open unit ball centered at the origin in $\R^n$ and let $\omega_m=\pi^{m/2}/\Gamma(1+m/2)$ denote the volume of the unit ball in $\R^m$, where $\Gamma$ is the gamma function. We write $s_+=\max\{s,0\}$ for the positive part of $s\in\R$ and $\mathbf1_E$ for the indicator function of a set $E$.

For bounded Lipschitz domains, Weyl's law \cite{NS} gives
\[
 \mu_k(\Om)\sim 4\pi^2\left(\frac{k}{\omega_n|\Om|}\right)^{2/n}
 \qquad\text{as }k\to\infty .
\]
P\'olya asked whether the leading term in Weyl's law bounds individual eigenvalues from above. With the above indexing, P\'olya's 1954 conjecture for planar membranes \cite{P54} reads $\mu_k(\Om)<4\pi(k+1)/|\Om|$ for $k\ge0$. In 1961, he proved the stronger bound $\mu_k(\Om)<4\pi k/|\Om|$ for $k\ge1$ on regularly tiling polygons \cite{P}. See also \cite[Remarks~2.3 and~2.5]{F20}. The modern conjecture extends the Weyl bound to arbitrary dimension.

\begin{conjecture}
For every nonempty bounded open set $\Om\subset\R^n$ with discrete Neumann spectrum and every integer $k\ge1$, we have
\[
 \mu_k(\Om)\le 4\pi^2\left(\frac{k}{\omega_n|\Om|}\right)^{2/n}.
\]
\end{conjecture}

The quantity $|\Om|^{2/n}\mu_k(\Om)$ is invariant under dilation. If $U$ is a disjoint union of $k$ equal balls, then $\mu_k(U)$ is the first positive eigenvalue of each ball. Hence
\[
 |U|^{2/n}\mu_k(U)=k^{2/n}\omega_n^{2/n}\mu_1(B).
\]
The ratio of $\mu_k(U)$ to the Weyl term is therefore independent of $k$. This observation leads to two natural questions. In a fixed dimension, for which indices does the Weyl bound hold uniformly over all open sets in the conjecture? For which indices does a finite disjoint union of balls maximize $\mu_k$ at fixed volume?

\subsection{P\'olya's conjecture for Neumann eigenvalues}
P\'olya's conjecture is equivalent to the counting inequality
\[
 \#\{j\ge0:\mu_j(\Om)<\lambda\}
 \ge \frac{\omega_n|\Om|}{(2\pi)^n}\lambda^{n/2},
 \qquad \lambda>0.
\]
Indeed, let $m$ be the number of eigenvalues strictly below $\lambda$. Since $\lambda>0$, we have $m\ge1$ and $\lambda\le\mu_m$. Applying the conjectured bound to $\mu_m$ and solving for $m$ gives the counting inequality. Conversely, if $\mu_k>0$, applying the counting inequality at $\lambda=\mu_k$ gives the conjectured bound, since at most $k$ eigenvalues lie strictly below $\mu_k$. The case $\mu_k=0$ is immediate.
In P\'olya's regular tilings \cite{P}, finitely many congruent copies of the polygon form a fundamental cell for a lattice. Neumann bracketing on large regions tiled by these cells and Weyl's law yield the counting bound. Kellner \cite{Ke} removed the regularity assumption on the tiling for polygons. Filonov \cite[Theorem~1.8]{F20} proved the conjecture in every dimension for bounded open sets with discrete Neumann spectrum that tile space by congruent copies.

Filonov, Levitin, Polterovich, and Sher \cite{FLPS} proved P\'olya's conjecture for the Neumann Laplacian on disks and the Dirichlet Laplacian on balls in every dimension. The Neumann case for higher-dimensional balls was subsequently settled in \cite{FLPS26,LiB}. Strict Neumann inequalities have also been proved for planar annuli \cite{DS} and spherical shells in dimensions $n\ge2$ \cite{LiS}.

For bounded convex planar domains, Filonov \cite{F25} obtained a lower bound of the form $c|\Om|\lambda$ for the Neumann counting function, with an explicit constant $c<1/(4\pi)$. Tang and Wang \cite{TW} proved the strict Neumann P\'olya inequality for bounded simply connected planar Lipschitz domains.

Let $\Om_i\subset\R^{n_i}$, $i=1,2$, be nonempty bounded open sets with discrete Neumann spectra. Laptev's Riesz mean inequality \cite{L} implies that if $n_1\ge2$ and $\Om_1$ satisfies the Neumann conjecture, then so does $\Om_1\times\Om_2$. He and Wang \cite{HW} proved that $(a\Om_1)\times\Om_2$ satisfies the conjecture for all sufficiently small $a>0$ when the factors are domains of dimensions $n_1,n_2\ge2$, $\Om_1$ has Lipschitz boundary, and $\Om_2$ has piecewise smooth boundary.

In a related direction, He, Jiang, Lin, and Wang \cite{HJLW} established a strengthened form of the Neumann counting inequality for several classes of domains and developed a method based on the removal of subdomains.

\subsection{Bounds for individual eigenvalues}
By averaging plane waves, Kr\"oger \cite{K} obtained a sharp upper bound on sums of Neumann eigenvalues. The corresponding first Riesz mean estimate yields an upper bound for $\mu_k$ that exceeds the Weyl term by a factor of $((n+2)/2)^{2/n}$ (Section~\ref{sec:trace}).

Gan, Jiang, and Lin \cite[Corollary~1.4]{GJL} refined the averaged estimate and proved that, for $n\ge5$, the conjectured bound holds for infinitely many indices on each nonempty bounded open set with discrete Neumann spectrum.
These indices may depend on $\Om$. Our first theorem establishes the strict inequality throughout an explicit initial range of indices depending only on the dimension.

\begin{theorem}\label{main}
Fix $n\ge6$, and let $\Om\subset\R^n$ be a nonempty bounded open set such that the embedding $H^1(\Om)\hookrightarrow L^2(\Om)$ is compact. For every integer $k$ satisfying
\begin{equation}\label{range}
 1\le k\le K_n:=
 \frac{1.7n-3.5}{n^2}(0.5175n)^{n/2},
\end{equation}
we have
\[
 \mu_k(\Om)<4\pi^2\left(\frac{k}{\omega_n|\Om|}\right)^{2/n}.
\]
\end{theorem}

For $n=6,7,8,9,10$, the values of $\lfloor K_n\rfloor$ in \eqref{range} are $5$, $15$, $46$, $147$, and $501$, respectively.

\subsection{Optimality of unions of balls}
We now turn to the maximization of $\mu_k$ at fixed volume in dimensions $n\ge2$. Szeg\H{o} \cite{S} proved that the disk maximizes $\mu_1$ among smooth simply connected planar domains of prescribed area. Weinberger \cite{W} removed the simple connectivity assumption and extended the result to higher dimensions. Bucur and Henrot \cite{BH} proved that the union of two disjoint equal balls maximizes $\mu_2$.

Let $\widetilde\mu_k(\rho)$ denote the variational eigenvalues of Bucur and Henrot \cite[Theorem~3]{BH} for a density $\rho$. For $\rho=\mathbf1_\Om$, restriction to $\Om$ preserves the weighted $L^2$ inner product and the Dirichlet integral and is therefore injective on each admissible trial space. The min--max principle gives $\mu_k(\Om)\le\widetilde\mu_k(\mathbf1_\Om)$. Applying the inequalities of Bucur and Henrot for general densities, we obtain
\[
 |\Om|^{2/n}\mu_k(\Om)\le k^{2/n}\omega_n^{2/n}\mu_1(B),
 \qquad k=1,2 .
\]
For $n\ge6$, Theorem~\ref{main} applied to $B$ at $k=1$ gives $\omega_n^{2/n}\mu_1(B)<4\pi^2\omega_n^{-2/n}$, so both sharp bounds lie strictly below the Weyl term.

Poliquin and Roy-Fortin \cite[Question~1.3]{PRF} raised the following question, which we state in our setting.

\begin{question}
For each integer $k\ge1$, is the supremum of $\mu_k$ among bounded planar open sets of prescribed area with compact embedding $H^1\hookrightarrow L^2$ attained by a disk or a finite disjoint union of disks?
\end{question}

Poliquin and Roy-Fortin \cite[Theorem~1.4]{PRF} gave a negative answer for $k=22$. What is the smallest index at which unions of disks cease to be optimal?

For $k=3$ and unit area, Bucur, Martinet, and Oudet \cite[Table~2]{BMO} report a value of $32.79$ for the domain computed numerically by Antunes and Freitas \cite{AF}, compared with $31.95$ for three equal disks. Bucur \cite[p.~319]{B26} suggested that $3$ is the first such index in the plane.

Our second theorem shows that the first such index is $3$ in every dimension $n\ge2$.

\begin{theorem}\label{three}
Fix $n\ge2$, and let $B$ be the unit ball in $\R^n$, with $\omega_n=|B|$. For every $V>0$, there exists a bounded connected Lipschitz domain $\Om\subset\R^n$ of volume $V$ such that
\[
 \mu_3(\Om)>
 \max_{\substack{|U|=V\\ U\ \text{a finite disjoint union of balls}}}\mu_3(U)
 =\left(\frac{3\omega_n}{V}\right)^{2/n}\mu_1(B).
\]
\end{theorem}

Three equal balls attain the maximum over unions of balls. For $n=2$ and $V=1$, this maximum is $3\pi(j'_{1,1})^2$, where $J_1$ denotes the Bessel function of the first kind of order one and $j'_{1,1}$ is the first positive zero of its derivative.

For $n\ge6$, the sequence $K_n$ is increasing, since
\[
 \frac{K_{n+1}}{K_n}>\frac{n}{n+1}\sqrt{0.5175(n+1)}>1.
\]
Thus $K_n\ge K_6>3$. In these dimensions, Theorems~\ref{main} and~\ref{three} give
\[
 (3\omega_n)^{2/n}\mu_1(B)
 <|\Om|^{2/n}\mu_3(\Om) <4\pi^2\left(\frac{3}{\omega_n}\right)^{2/n}
\]
for the domains constructed in Theorem~\ref{three}.

\subsection{Outline of the proofs}
In Sections~\ref{sec:trace}--\ref{endfirst}, we bound the Neumann counting function from below in terms of the trace and Hilbert--Schmidt norm of an integral operator on a frequency sphere. The distribution of spherical chords determines the radial weight in the resulting Fourier integral. We bound this weight by a Gaussian plus a correction for short chords. Polarization reduces the estimate of the Gaussian term to a bound on the mean overlap of the unit ball with its Gaussian translates.

In Sections~\ref{triangle}--\ref{proofthree}, we join three slightly elongated balls whose centers form an equilateral triangle. The first variation of the Dirichlet energy is negative for modes parallel to the axes of elongation and positive for perpendicular modes. Reflection across the three interfaces relates the coefficients of the first modes on adjacent pieces. Combining these relations around the triangle bounds the axial components in terms of the energy of the orthogonal remainders. The resulting increase in $\mu_3$ dominates the loss of volume caused by the cuts.

\section{The Neumann form on a frequency sphere}\label{sec:trace}
Throughout Sections~\ref{sec:trace}--\ref{endfirst}, let $n$ and $\Om$ satisfy the hypotheses of Theorem~\ref{main}. Our convention for complex inner products is $\langle f,g\rangle_{L^2(\eta)}=\int f\overline g\dd\eta$, linear in the first argument.

\subsection{Plane waves and spectral projections}\label{sec:plane}
For $\lambda>0$, Kr\"oger's plane-wave argument \cite{K} yields the following lower bound for the first Riesz mean.
\[
 \sum_{j\ge0}(\lambda-\mu_j)_+
 \ge\frac{2}{n+2}\frac{\omega_n|\Om|}{(2\pi)^n}\lambda^{1+n/2}.
\]
If $\mu_k>0$, the sum at $\lambda=\mu_k$ is at most $k\mu_k$. Solving for $\mu_k$, we obtain
\[
 \mu_k\le 4\pi^2\left(\frac{(n+2)k}{2\omega_n|\Om|}\right)^{2/n}.
\]
The bound also holds when $\mu_k=0$.

We use $\|\cdot\|_2$ for the $L^2(\Om)$ norm. To derive the Riesz mean inequality, apply the spectral theorem \cite[Theorem~3.1]{Lau} to the coercive form $\int_\Om (|\nabla u|^2+|u|^2)\dd x$ on $H^1(\Om)$. Subtracting the $L^2$ term gives
\[
 \|\nabla u\|_2^2=\sum_{j\ge0}\mu_j|\langle u,\psi_j\rangle|^2
 \qquad\text{for every }u\in H^1(\Om),
\]
where $(\psi_j)$ is an orthonormal basis of Neumann eigenfunctions in $L^2(\Om)$.

Each plane wave $v_\xi(x)=\ee^{\ii x\cdot\xi}$ restricts to a function in $H^1(\Om)$. Dropping the negative terms in the expansion of $\lambda\|v_\xi\|_2^2-\|\nabla v_\xi\|_2^2$, we obtain
\[
 |\Om|(\lambda-|\xi|^2)
 \le \sum_{j\ge0}(\lambda-\mu_j)_+|\langle v_\xi,\psi_j\rangle|^2.
\]
Integrating over $|\xi|<\sqrt\lambda$ and applying Plancherel's theorem \cite[Chapter~6]{SS} to the zero extensions of the $\psi_j$ in $L^2(\R^n)$ yields the Riesz mean bound.

To estimate the counting function directly, we consider plane waves with frequencies on a common sphere and retain the mixed terms in the shifted and rescaled Neumann form. Integrating their squared moduli gives the squared Hilbert--Schmidt norm of an integral operator. The geometric factor in the form and the radial density of the displacement depend only on the chord length. The Fourier factor also records the direction of the chord.

Fix an integer $k\ge1$. By dilation we normalize $|\Om|=\omega_n$ throughout the remainder of Sections~\ref{sec:trace}--\ref{endfirst}. The Weyl term is then the squared radius $R^2$ of the frequency ball whose volume satisfies $|\Om|\,|RB|=(2\pi)^n k$. Thus
\begin{equation}\label{normal}
 R=2\Gamma(1+n/2)^{2/n}k^{1/n},\qquad
 \frac{\omega_n^2 R^n}{(2\pi)^n}=k.
\end{equation}

For a finite Borel measure $\rho$ on $\R^n$, we use the convention $\widehat\rho(\xi)=\int\ee^{\ii x\cdot\xi}\dd\rho(x)$. Normalize the Fourier transform $F$ of the indicator of $\Om$ by its value at the origin and define a measure $P$ by
\[
 F(\xi)=\omega_n^{-1}\int_\Om\ee^{\ii x\cdot\xi}\dd x,\qquad
 \dd P(\xi)=\frac{\omega_n}{(2\pi)^n}|F(\xi)|^2\dd\xi.
\]
By Plancherel's theorem, $P$ is a probability measure. We denote integration against $P$ by $\E_P$.

\begin{lemma}\label{index}
Let $R$ be the frequency radius in \eqref{normal} and $F$ the normalized Fourier transform of $\mathbf{1}_{\Om}$. For a nonzero finite positive Borel measure $\eta$ on $B$, define $A$ as the integral operator on $L^2(\eta;\mathbb C)$ given by
\[
 (Af)(p)=\int A(p,q)f(q)\dd\eta(q),\qquad A(p,q)=(1-p\cdot q)F(R(q-p)).
\]
Then $A$ is self-adjoint and trace class, $\Tr A>0$, and
\[
 \#\{j\ge0:\mu_j(\Om)<R^2\}\ge\frac{(\Tr A)^2}{\Tr(A^2)}.
\]
In particular,
\[
 k\Tr(A^2)<(\Tr A)^2\quad\Longrightarrow\quad \mu_k(\Om)<R^2.
\]
\end{lemma}
\begin{proof}
For $f\in L^2(\eta;\mathbb C)$, define
\[
 (Tf)(x)=\int\ee^{\ii Rp\cdot x}f(p)\dd\eta(p).
\]
Differentiation under the integral gives $Tf\in H^1(\Om)$. Since $T$ and $\partial_jT$ have bounded kernels on a space of finite measure, they are Hilbert--Schmidt from $L^2(\eta)$ to $L^2(\Om)$. For each such operator $S$, the product $S^*S$ is trace class and its trace equals the squared Hilbert--Schmidt norm of $S$ \cite{Si}. Comparing kernels and taking traces, we obtain
\begin{align*}
 A&=\frac{1}{\omega_n}\left(T^*T-\frac1{R^2}
          \sum_{j=1}^n(\partial_jT)^*\partial_jT\right),\\
 \Tr A&=\int(1-|p|^2)\dd\eta(p)>0 .
\end{align*}
In particular, $A$ is self-adjoint and trace class, with
\[
 R^2\omega_n\langle Af,f\rangle
 =R^2\|Tf\|_2^2-\|\nabla Tf\|_2^2.
\]

Let $\Pi$ be the orthogonal projection in $L^2(\eta)$ onto the span of $T^*\psi_j$ for $\mu_j<R^2$, where the $\psi_j$ form an orthonormal basis of Neumann eigenfunctions. For $f\in\ker\Pi$, the function $Tf$ is orthogonal to the corresponding eigenfunctions. The spectral representation of the Neumann form above therefore gives
\[
 R^2\omega_n\langle Af,f\rangle
 =\sum_{\mu_j\ge R^2}(R^2-\mu_j)|\langle Tf,\psi_j\rangle|^2\le0.
\]
Taking the trace on the two orthogonal subspaces gives
\[
 0<\Tr A=\Tr(\Pi A)+\Tr\bigl((I-\Pi)A(I-\Pi)\bigr)
 \le\Tr(\Pi A).
\]

In the Hilbert--Schmidt inner product, $\|\Pi\|_{\mathrm{HS}}^2=\operatorname{rank}\Pi$, and $\|A\|_{\mathrm{HS}}^2=\Tr(A^2)$. The squared length of the projection of $\Pi$ onto the line spanned by $A$ is at most $\operatorname{rank}\Pi$. Since the range of $\Pi$ is spanned by the vectors $T^*\psi_j$ with $\mu_j<R^2$, we obtain
\[
 \frac{(\Tr A)^2}{\Tr(A^2)}
 \le \frac{(\Tr(\Pi A))^2}{\Tr(A^2)}
 \le \Tr(\Pi^2)=\operatorname{rank}\Pi
 \le\#\{j\ge0:\mu_j(\Om)<R^2\}.
\]
\end{proof}

\subsection{The chord distribution}\label{sec:chord}
Lemma~\ref{index} reduces the eigenvalue bound to finding a measure for which $k\Tr(A^2)/(\Tr A)^2<1$. Let $\eta$ be the uniform probability measure on $a\mathbb S^{n-1}$, where $0<a<1$ and $\mathbb S^{n-1}=\partial B$. For $p,q\in a\mathbb S^{n-1}$, the frequencies $Rp$ and $Rq$ lie on the sphere of radius $aR$, and the kernel depends only on the displacement $q-p$.

Safarov \cite[eqs.~(2.7)--(2.8)]{Safarov} used superpositions of plane waves on a frequency sphere to compare the Dirichlet and Neumann counting functions. Here the sphere has radius $aR$ while the spectral threshold is $R^2$. The diagonal value $1-a^2>0$ gives the positive trace needed in Lemma~\ref{index}.

We parametrize $a$ by $b>0$. For $\xi=R(q-p)$, we measure the squared chord length $|q-p|^2$ in units of $4a^2/n$ by setting
\[
 a=(1+2b/n)^{-1/2},\qquad s=\frac{n|q-p|^2}{4a^2}=\frac{n|\xi|^2}{4a^2R^2}.
\]
Expanding $|p-q|^2$ gives
\[
 1-p\cdot q=1-a^2+\tfrac12|p-q|^2=(1-a^2)(1+s/b).
\]

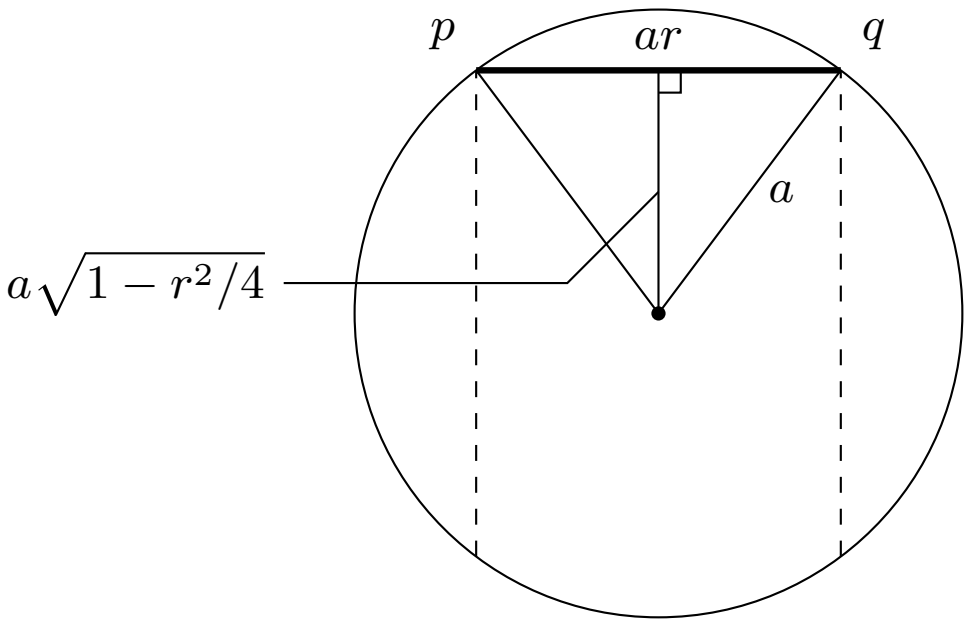
\begin{figure}[htbp]
\centering
\begin{tikzpicture}[scale=1.34,font=\small]
\draw (0,0) circle (1.5);
\draw[dashed] (-.9,-1.2)--(-.9,1.2) (.9,-1.2)--(.9,1.2);
\draw[very thick] (-.9,1.2) node[above left]{$p$}--node[above]{$ar$}(.9,1.2) node[above right]{$q$};
\draw (-.9,1.2)--(0,0)--node[right]{$a$}(.9,1.2);
\draw (0,0)--(0,1.2);
\draw[thin] (0,.6)--(-.45,.15)--(-1.85,.15) node[left]{$a\sqrt{1-r^2/4}$};
\draw (0,1.09)--(.11,1.09)--(.11,1.2);
\fill (0,0) circle(1pt);
\end{tikzpicture}
\caption{The midpoints of parallel chords of length $ar$, with $0<r<2$, form a sphere of radius $a\sqrt{1-r^2/4}$ in the central hyperplane perpendicular to the chords.}
\label{fig:chord}
\end{figure}

Fix $v=q-p$ with $0<|v|\le2a$. The possible midpoints $m=(p+q)/2$ are precisely the points of $v^\perp$ satisfying
\[
 |m|=\sqrt{a^2-\frac{|v|^2}4}
 =a\sqrt{1-r^2/4},\qquad r=|v|/a.
\]
Indeed, $p=m-v/2$ and $q=m+v/2$ then lie on $a\mathbb S^{n-1}$. Thus a single spherical section describes all pairs with a given displacement (Figure~\ref{fig:chord}).

For independent $p,q$ with law $\eta$, the angle $\theta$ between them has density $c_n\sin^{n-2}\theta$ on $(0,\pi)$, where the beta integral \cite[(5.12.1)--(5.12.2)]{DLMF} gives
\[
 c_n=\frac{\Gamma(n/2)}{\sqrt\pi\,\Gamma((n-1)/2)}.
\]
The chord subtending $\theta$ has normalized length $r=2\sin(\theta/2)$. The section radius in units of $a$ is $\cos(\theta/2)=\sqrt{1-r^2/4}$. Since $\sin\theta=r\cos(\theta/2)$ and $\dd r=\cos(\theta/2)\dd\theta$, the law of $r$ is
\[
 c_n r^{n-2}(1-r^2/4)^{(n-3)/2}\dd r,\qquad 0<r<2.
\]

By rotational invariance, the conditional distribution of the direction of $(q-p)/a$ given its length is uniform. Dividing the radial density by the area $n\omega_n r^{n-1}$ of a sphere of radius $r$ gives the density with respect to Lebesgue measure on $\R^n$,
\[
 \frac{c_n}{n\omega_n r}(1-r^2/4)_+^{(n-3)/2},\qquad r>0.
\]

Now $\Tr A=1-a^2$, and $\Tr(A^2)$ is the integral of $|A(p,q)|^2$ against $\eta\otimes\eta$. Dilation by $aR$ sends the normalized displacement $(q-p)/a$ to $\xi=R(q-p)$. We extend the chord variables to all $\xi\in\R^n$ by setting $r=|\xi|/(aR)$ and $s=s(\xi)=n|\xi|^2/(4a^2R^2)$, so that $r=2\sqrt{s/n}$. Using \eqref{normal} and the definition of $P$, we obtain
\[
 \frac{k|F(\xi)|^2}{(aR)^n}\dd\xi
 =\frac{\omega_n}{a^n}\dd P(\xi).
\]

Thus the prefactor is independent of $R$. Multiplying by the displacement density and the squared form factor $(1+s/b)^2$ yields
\begin{equation}\label{chord}
 \frac{k\Tr(A^2)}{(\Tr A)^2}=C\,\E_P W(s),\quad
 C=\frac{c_n}{2\sqrt n\,a^n},\quad
 W(s)=\frac{(1+s/b)^2}{\sqrt s}(1-s/n)_+^{(n-3)/2}.
\end{equation}
Since $P(\{0\})=0$, we may set $W(0)=0$ and assign the value zero at $s=0$ to the singular correction in \eqref{shortbound}. The bound $|F|\le1$ gives a bounded density for $P$, so the radial integrand is $O(|\xi|^{n-2})$ near zero.

\section{A geometric comparison for the trace}
\subsection{Polarization and the overlap of two balls}
The set $\Om$ enters \eqref{chord} through the Fourier probability measure $P$ defined in Section~\ref{sec:plane}. For a Gaussian weight, Fourier inversion turns the integral against $P$ into an average over pairs of points in $\Om$. The next lemma compares such averages with those in the unit ball $B$.

\begin{lemma}\label{distance}
Let $\Om$ be a bounded open set with $|\Om|=|B|=\omega_n$. For every bounded nonnegative nonincreasing function $g$ on $[0,\infty)$, we have
\begin{equation}\label{rearr}
 \int_{\Om\times\Om}g(|v-v'|)\dd v\dd v'
 \le \int_{B\times B}g(|v-v'|)\dd v\dd v'.
\end{equation}
\end{lemma}
\begin{proof}
The comparison \eqref{rearr} follows from the Riesz rearrangement inequality \cite[Theorem~3.7]{LL} applied to $g$ truncated at the larger of the diameters of $\Om$ and $B$. We prove it directly by reflection. For a bounded Borel set $E$ of volume $\omega_n$, put
\[
 I(E)=\int_{E\times E}g(|x-y|)\dd x\dd y,\qquad
 \Delta(E)=|B\setminus E|=|E\setminus B|.
\]
Choose ${R_*}>1$ such that $\Om\subset {R_*}B$. The polarization argument concerns sets $E\subset {R_*}B$ of volume $\omega_n$.

We first show that polarization cannot decrease $I(E)$. Let $\sigma_1$ denote the uniform probability measure on the unit sphere. For the half-space $H=\{x:x\cdot\theta<\tau\}$, where $|\theta|=1$ and $0<\tau<R_*$, reflection across $\partial H$ sends $x$ to $x^*=x+2(\tau-x\cdot\theta)\theta$. The polarization $E^H$ replaces $E\cap\{x,x^*\}$ by $\{x\}$ whenever $x\in H$ and exactly one of the two points belongs to $E$. All other pairs and points of $\partial H$ are unchanged. Polarization preserves volume and keeps the set in $R_*B$, since $|x^*|^2-|x|^2=4\tau(\tau-x\cdot\theta)>0$ for $x\in H$.

For $x,y\in H$, the two distances between the reflection pairs satisfy
\[
 |x-y|=|x^*-y^*|,\qquad
 |x-y^*|^2=|x^*-y|^2=|x-y|^2+4(\tau-x\cdot\theta)(\tau-y\cdot\theta).
\]

\begin{figure}[htbp]
\centering
\begin{tikzpicture}[x=1.08cm,y=1.08cm,font=\small,line cap=round,line join=round]
 \fill[black!5] (-1.5,0) circle(1.63);
 \draw[black!55] (-1.5,0) circle(1.63);
 \node at (-2.56,.63) {$B$};
 \draw[thick] (0,-1.72)--(0,1.72) node[above] {$\partial H$};
 \node at (-2.5,1.56) {$H$};
 \fill (-1.5,0) circle(1pt) node[left] {$0$};
 \coordinate (X) at (-.74,.75);
 \coordinate (Y) at (-1.86,-.86);
 \coordinate (XX) at (.74,.75);
 \coordinate (YY) at (1.86,-.86);
 \draw[densely dashed] (X)--(YY) (Y)--(XX);
 \draw[very thick] (X)--(Y) (XX)--(YY);
 \draw[<-,shorten <=2pt] (X)--(XX);
 \draw[<-,shorten <=2pt] (Y)--(YY);
 \fill (X) circle(1.35pt) node[above] {$x$};
 \fill (XX) circle(1.35pt) node[above] {$x^*$};
 \fill (Y) circle(1.35pt) node[below] {$y$};
 \fill (YY) circle(1.35pt) node[below] {$y^*$};
\end{tikzpicture}
\caption{Polarization towards the half-space containing the origin. The solid oblique segments are shorter than the dashed diagonals.}
\label{fig:reflect}
\end{figure}
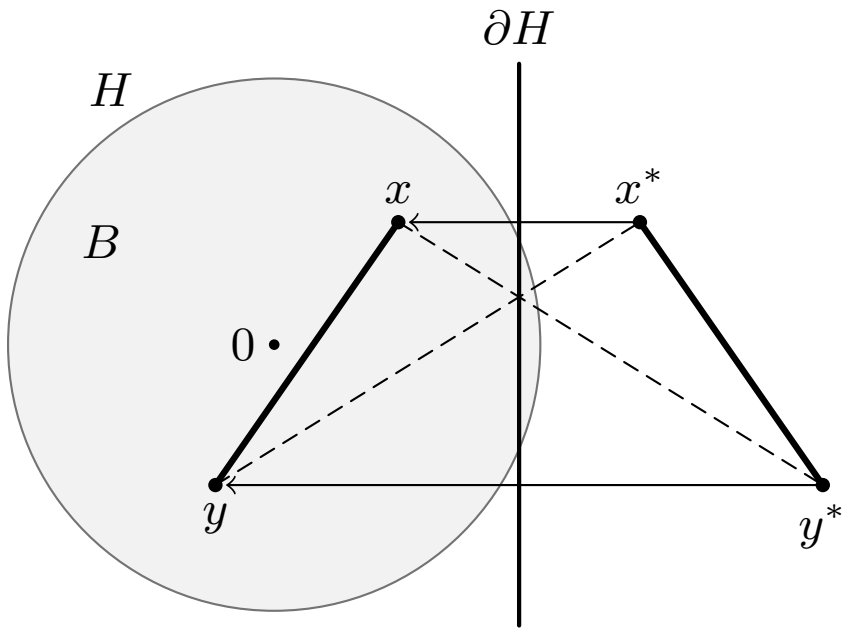

The integral $I(E)$ decomposes over $H\times H$ into four contributions from the two reflection pairs. If either pair contains zero or two points of $E$, polarization leaves the sum of the four contributions unchanged. If each pair has exactly one point in $E$, polarization selects the shorter distance (Figure~\ref{fig:reflect}). Since $g$ is nonincreasing, $I(E^H)\ge I(E)$.

We next estimate how much polarization reduces $\Delta(E)$ on average. The proof follows the reflection argument of Burchard and Fortier \cite[Lemmas~5.1 and~5.3]{BF}, with $\Delta(E)=|E\mathbin{\triangle}B|/2$. Only reflection pairs that straddle the boundary of $B$ can increase $|E\cap B|$. The gain for a fixed half-space is therefore
\[
 \Delta(E)-\Delta(E^H)
 =\int_{B\setminus E}\mathbf1_{E\setminus B}(x^*)\dd x .
\]
Indeed, if $|x|<1\le|x^*|$, then $x\in H$.

Each pair $x\in B\setminus E$, $y\in E\setminus B$ determines a unique reflecting hyperplane, the perpendicular bisector of $[x,y]$, with
\[
 \theta=\frac{y-x}{|y-x|},\qquad
 0<\tau=\frac{|y|^2-|x|^2}{2|y-x|}\le\frac{|x|+|y|}{2}<{R_*}.
\]
In particular, $x^*=y$ and $x\in H$. For fixed $x$, use polar coordinates $y=x+r\theta$. Since $r=2(\tau-x\cdot\theta)>0$ for the contributing pairs, the volume element is
\[
 \dd y=n\omega_n r^{n-1}\dd r\dd\sigma_1(\theta)
 =2n\omega_n|x-y|^{n-1}\dd\tau\dd\sigma_1(\theta).
\]

The two sets $B\setminus E$ and $E\setminus B$ have the same volume $\Delta(E)$. Averaging the gain, applying Tonelli's theorem and using $|x-y|\le2{R_*}$, we obtain
\begin{align*}
 \frac1{R_*}\int_0^{R_*}\int\bigl(\Delta(E)-\Delta(E^H)\bigr)
 \dd\sigma_1(\theta)\dd\tau
 &=\frac1{2{R_*}n\omega_n}
 \int_{B\setminus E}\int_{E\setminus B}\frac{\dd y\dd x}{|x-y|^{n-1}}\\
 &\ge\frac{\Delta(E)^2}{n\omega_n(2{R_*})^n}.
\end{align*}

Consider all sets obtained from $\Om$ by finitely many such polarizations. Each $E^H$ is again in this family, so
\[
 \Delta(E)-\inf_{E'}\Delta(E')\ge\frac{\Delta(E)^2}{n\omega_n(2{R_*})^n}.
\]
Letting $\Delta(E)$ decrease to its infimum shows that the infimum is zero. Discarding the common pairs in $(E\cap B)^2$ gives
\[
 I(\Om)-I(B)\le I(E)-I(B)
 \le g(0)\bigl(\omega_n^2-|E\cap B|^2\bigr)
 \le 2\omega_n g(0)\Delta(E).
\]
Taking the infimum proves \eqref{rearr}.

\end{proof}

Grouping the pairs on the right-hand side of \eqref{rearr} by their displacement $w$, we obtain
\[
 \int_{B\times B}g(|v-v'|)\dd v\dd v'
 =\int_{\R^n}g(|w|)\,|B\cap(B+w)|\dd w .
\]

\begin{figure}[htbp]
\centering
\begin{tikzpicture}[x=1.08cm,y=1.08cm,font=\small,line cap=round]
 \begin{scope}
  \clip (0,0) circle(1.6);
  \fill[black!16] (0,0) circle(1.6);
  \fill[white] (1.2,0) circle(1.6);
 \end{scope}
 \draw[thin] (0,0) circle(1.6);
 \draw[thin,dashed] (1.2,0) circle(1.6);
 \draw[black!55] (-1.48324,.6)--(1.48324,.6);
 \draw[very thick] (-1.48324,.6)--(-.28324,.6);
 \draw[->] (0,0)--node[below] {$r$} (1.2,0);
 \fill (0,0) circle(1pt);
 \node at (.6,-1.97) {Loss under translation};
 \begin{scope}[shift={(5.55,0)}]
  \begin{scope}
   \clip (0,0) circle(1.6);
   \fill[black!16] (-.6,-1.6) rectangle (.6,1.6);
  \end{scope}
  \draw[thin] (0,0) circle(1.6);
  \draw[thin,dashed] (-.6,-1.48324)--(-.6,1.48324) (.6,-1.48324)--(.6,1.48324);
  \draw[black!55] (-1.48324,.6)--(1.48324,.6);
  \draw[very thick] (-.6,.6)--(.6,.6);
  \draw[<->] (-.6,0)--node[below] {$r$} (.6,0);
  \node at (0,-1.97) {Central slab};
 \end{scope}
\end{tikzpicture}
\caption{The shaded sets have equal volume by Cavalieri's principle. Every line parallel to the translation cuts them in segments of equal length.}
\label{fig:slab}
\end{figure}
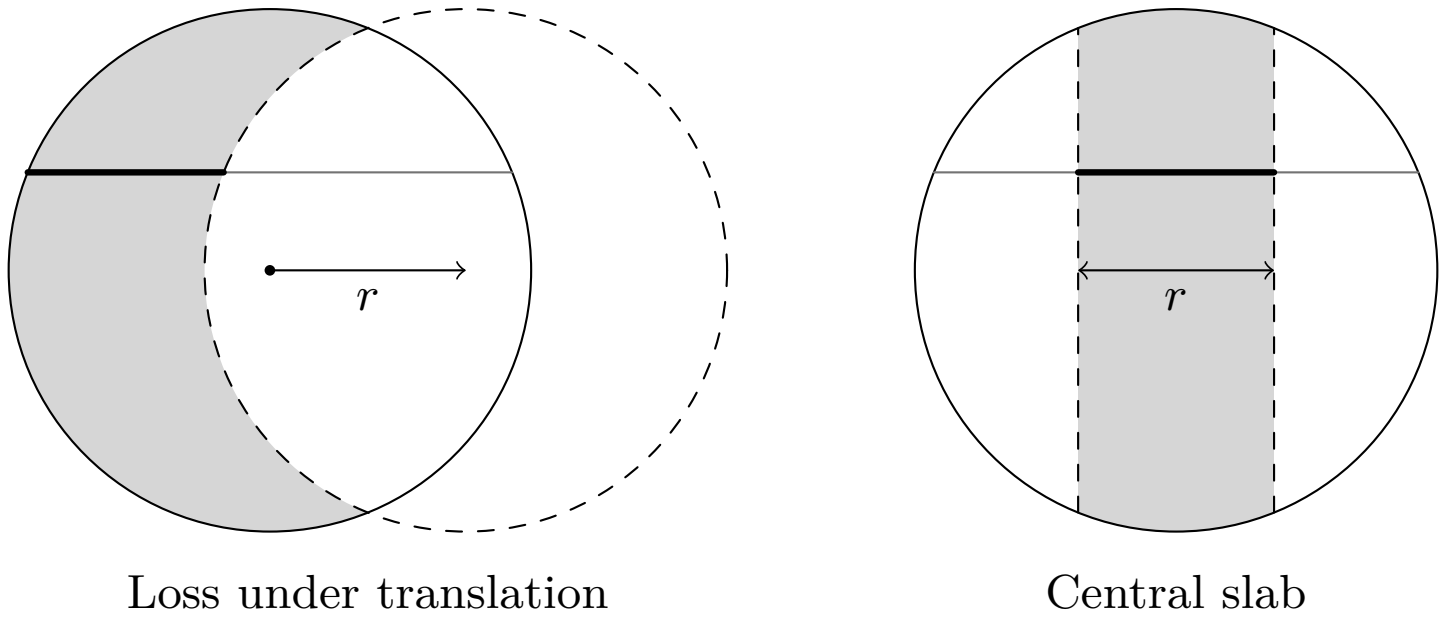

Fix a unit vector $u$, put $r=|w|$, rotate $w$ to $ru$, and slice the ball along lines parallel to $u$. On each line, the loss of length is the smaller of $r$ and the chord length. Thus
\begin{align*}
 \omega_n-|B\cap(B+ru)|
 &=\int_{|v|<1,\ v\in u^\perp}\min\{r,2\sqrt{1-|v|^2}\}\dd v\\
 &=\omega_{n-1}\int_0^r(1-s^2/4)_+^{(n-1)/2}\dd s .
\end{align*}
Indeed, the chords of length greater than $s$ project onto a ball of radius $\sqrt{1-s^2/4}$ for $0\le s<2$. The lost volume equals the volume of the part of $B$ in the central slab of width $r$ by the same slicing argument (Figure~\ref{fig:slab}). Thus
\begin{equation}\label{cap}
 \frac{|B\cap(B+ru)|}{\omega_n}
 =1-\frac{2\omega_{n-1}}{\omega_n}
 \int_0^{r/2}(1-v^2)_+^{(n-1)/2}\dd v.
\end{equation}

The overlap is nonincreasing in $r$, since a chord of length $s$ contributes $(s-r)_+$.

\subsection{Gaussian translations}
Let $G$ be a standard Gaussian vector in $\R^n$. Here $\E$ denotes expectation with respect to the indicated Gaussian law. Let $R$ be as in \eqref{normal} and let $a$ denote the dimensionless radius introduced in Section~\ref{sec:chord}. For $d>0$ and $k\ge1$, define $\sigma>0$ and $z_k$ by
\begin{equation}\label{scales}
 \sigma^2=\frac{dn}{2a^2R^2},\qquad
 z_k=\frac{n\sigma}{2\sqrt2}=\frac{n^{3/2}\sqrt d}{4aR}.
\end{equation}

The Fourier transform of the measure $P$ from Section~\ref{sec:plane} at $w$ equals $|\Om\cap(\Om+w)|/\omega_n$ by Plancherel's theorem \cite[Chapter~6]{SS}. Averaging over the Gaussian displacement $w=\sigma G$ and using $\E\ee^{\ii\sigma G\cdot\xi}=\ee^{-\sigma^2|\xi|^2/2}=\ee^{-ds}$, we obtain
\begin{equation}\label{translate}
 \E_P\ee^{-ds}=\E\frac{|\Om\cap(\Om+\sigma G)|}{\omega_n}
 \le Q_n(z_k),\qquad
 Q_n(z)=\E\frac{|B\cap(B+2\sqrt2 zG/n)|}{\omega_n}.
\end{equation}
The expected overlap volume is the integral over $\Om\times\Om$ of the density of $\sigma G$ evaluated at $x-y$. Applying Lemma~\ref{distance} and dividing by $\omega_n$ gives the desired inequality. By \eqref{cap}, $Q_n(z)$ decreases with $z$ on $[0,\infty)$.

The slab formula \eqref{cap} has a geometric interpretation in one higher dimension. Substitute $v=\sqrt2 u|G|/n$. The width of the slab contributes a factor $|G|$ to the radial measure. Multiplication by this factor changes $r^{n-1}\ee^{-r^2/2}$ to $r^n\ee^{-r^2/2}$. Thus, with $\chi_{n+1}$ denoting the length of a standard Gaussian vector in $\R^{n+1}$,
\begin{equation}\label{slab}
 1-Q_n(z)=\frac2{\sqrt\pi}\int_0^z
 \E\left(1-\frac{2u^2\chi_{n+1}^2}{n^2}\right)_+^{(n-1)/2}\dd u .
\end{equation}
The factor $\E|G|$ accounts for the change in the radial measure. Evaluating this moment in polar coordinates gives the normalization in \eqref{slab},
\[
 \frac{2\sqrt2}{n}\frac{\omega_{n-1}}{\omega_n}\E|G|
 =\frac{2\sqrt2}{n}
 \frac{\Gamma(1+n/2)}{\sqrt\pi\,\Gamma((n+1)/2)}
 \frac{\sqrt2\,\Gamma((n+1)/2)}{\Gamma(n/2)}
 =\frac2{\sqrt\pi}.
\]

At distance $\sqrt t$ from the center of the unit ball, the cross-sectional area is $(1-t)_+^{p_n}$ times the equatorial area, where $p_n=(n-1)/2$. For the rest of this section and in Sections~\ref{sec:gaussian} and~\ref{endfirst}, we set $y=1/n$.

\begin{lemma}\label{overlap}
Let $Q_n$ be the mean overlap fraction defined in \eqref{translate}. For $n\ge5$ and $0\le z\le 0.4$, we have
\begin{equation}\label{third}
 Q_n(z)\le q(z):=1-\frac2{\sqrt\pi}\bigl(z-z^3/3+0.095z^5\bigr).
\end{equation}
\end{lemma}
\begin{proof}
Put $m=\max\{1,p_n-2\}$. The second derivative of the profile is bounded below almost everywhere on $t\ge0$ by
\[
 p_n(p_n-1)(1-mt).
\]
For $0<t<1$ and $0\le p_n-2\le1$, we have $(1-t)^{p_n-2}\ge1-t$. For $p_n-2\ge1$, convexity gives $(1-t)^{p_n-2}\ge1-(p_n-2)t$. For $t>1$, the profile vanishes, and $1-mt\le0$. Since the first derivative of the profile is continuous at $t=1$, integration over the two intervals gives
\[
 (1-t)_+^{p_n}\ge 1-p_n t+\frac{p_n(p_n-1)}2t^2
 -\frac{p_n(p_n-1)m}6t^3 .
\]

In \eqref{slab}, take $t=2u^2\chi_{n+1}^2/n^2$. Radial integration gives
$\E \chi_{n+1}^{2i}=\prod_{j=1}^i(n+2j-1)$. The first two factors pair with $2p_n=n-1$ and $2(p_n-1)=n-3$, while
\[
 \frac{2m(n+5)}{n^2}=\frac{\max\{2,n-5\}(n+5)}{n^2}\le1 .
\]
The last inequality controls the negative term involving $\E \chi_{n+1}^6$. Integrating the resulting lower bound in \eqref{slab} from $u=0$ to $u=z$, we obtain
\[
 \frac{\sqrt\pi}2(1-Q_n(z))
 \ge z-(1-y^2)\frac{z^3}3
 +(1-y^2)(1-9y^2)\left(\frac{z^5}{10}-\frac{z^7}{42}\right).
\]

Using $(1-y^2)(1-9y^2)\ge1-10y^2$, we bound this expression from below by
\[
 z-\frac{z^3}3+z^5\left(\frac1{10}-\frac{z^2}{42}\right)
 +y^2z^3\left(\frac13-z^2\right).
\]
For $z\le0.4$, the coefficient of $z^5$ is greater than $0.095$ and the last term is nonnegative.
\end{proof}

\section{A tangent Gaussian and the short chords}\label{sec:gaussian}
We seek an upper bound for the weight $W$ in \eqref{chord} by a multiple of $\ee^{-ds}$ away from the origin. Near the origin we estimate the excess using the density of $P$. The contact point $h$ determines $b$ and hence the radius $aR$ of the frequency sphere.

Recall that $y=1/n$. Set
\[
 x=5y,\quad H=1.7-3.5y,\quad c=0.5175,\quad
 d=17/124,\quad \ell=0.482 .
\]
All terminating decimals in Sections~\ref{sec:gaussian} and~\ref{endfirst} denote exact rational numbers.
With this notation, $K_n=yH(cn)^{n/2}$.
Choose $h$ and $b$ by
\begin{equation}\label{choice}
 w=1-x/10,\qquad h=\frac{31}{15w},\qquad
 \frac{2}{b+h}=\frac{1-3y}{2(1-hy)}+\frac1{2h}-d .
\end{equation}
The last equation makes $g(s)=W(s)\ee^{ds}$ stationary at $h$.
With this choice, $h$ and $1-hy$ have a common linear denominator, which reduces the subsequent root comparisons to polynomials of degree at most three.

\subsection{The parameters}
Let $p=1/10$, $r=77/150$ and $V=1-rx$. Then $w=1-px$ and $1-hy=V/w$.
The quadratics
\[
 \mathcal{A}_0=1-\frac{7961}{11250}x+\frac{263}{3750}x^2,\qquad
 \mathcal{A}_1=1-\frac{3079}{6750}x+\frac{x^2}{50}
\]
satisfy
\[
 \tfrac52 \mathcal{A}_0=\tfrac{31}{15}(1-3y)w+V(w-17/30),
 \qquad \tfrac32 \mathcal{A}_1=4Vw-\tfrac52 \mathcal{A}_0 .
\]
Define two further polynomials by
\[
 P_0=w\mathcal{A}_0+0.496x\mathcal{A}_1,\qquad \mathcal{A}_2=\frac{3.1\mathcal{A}_1+1.205w\mathcal{A}_0}{4.305}.
\]
Equation \eqref{choice} gives
\begin{align*}
 b&=\frac{31\mathcal{A}_1}{25w\mathcal{A}_0},& 1+h/b&=\frac{8Vw}{3\mathcal{A}_1},\\
 1+2by&=\frac{P_0}{w\mathcal{A}_0},& 1+\ell/b&=\frac{4.305\mathcal{A}_2}{3.1\mathcal{A}_1}.
\end{align*}
Put $U=(1-3y)/2-d$. Regarding $x$ as a real variable and setting $y=x/5$, we obtain on $[0,1]$
\[
 \mathcal{A}_1\ge \mathcal{A}_0>0,\qquad 5\mathcal{A}_0>3\mathcal{A}_1,\qquad w\mathcal{A}_0\ge(1-62x/75)\mathcal{A}_1 .
\]
Indeed, $\mathcal A_0\ge 1-7961/11250>0$. Expanding and using $0\le x^2\le x$ gives $\mathcal A_1-\mathcal A_0\ge0.20x$ and $w\mathcal A_0-(1-62x/75)\mathcal A_1\ge0.21x$. The quadratic $5\mathcal A_0-3\mathcal A_1$ is decreasing on $[0,1]$ and exceeds $0.12$ at $x=1$.
Consequently
\[
 1.24\le b<h\le62/27<n,\qquad
 0<bU=0.45(1-62x/75)\mathcal{A}_1/(w\mathcal{A}_0)\le0.45 .
\]

\subsection{The Gaussian majorant}
Set $M=W(h)\ee^{dh}$. The next lemma gives a short-chord estimate under two lower bounds on $M\sqrt\ell$.
\begin{lemma}\label{major}
Suppose that
\begin{equation}\label{conditions}
 M\sqrt\ell>1.45,\qquad M\sqrt\ell>(1+\ell/b)^2\ee^{-U\ell}.
\end{equation}
Then for $s>0$ and $t=\sqrt{s/\ell}$,
\begin{equation}\label{shortbound}
 W(s)\le M\ee^{-ds}+s^{-1/2}(1-t)_+(1-0.45t)_+ .
\end{equation}
For $1\le k\le K_n$, the expectation of the second term multiplied by $C$ is less than $0.28y^2$.
\end{lemma}
\begin{proof}
On $(0,n)$,
\[
 (\log g)''=\frac1{2s^2}-\frac2{(b+s)^2}-\frac{n-3}{2(n-s)^2}
\]
is negative for $s\ge b$ and strictly decreasing for $0<s<b$, since $4/(b+s)^3<1/s^3$ there. Thus $g\le M$
on $[b,n)$, and $(\log g)'$ is concave on $(0,b]$ and positive at $b$.
Hence $(\log g)'$ can change sign on $(0,b)$ only from negative to positive, so $g$ takes its maximum on $[\ell,b]$ at an endpoint.

For $0<s\le\ell$, $\sqrt{s}\,g(s)\le f(s)=(1+s/b)^2\ee^{-Us}$.
The secant slope $(f(s)-1)/s$ is increasing. Indeed,
\begin{align*}
 b^2\ee^{Us}\frac{\mathrm d}{\mathrm ds}\left(\frac{f(s)-1}{s}\right)
 &=1-2bU-Us+\frac{b^2}{s^2}\bigl(\ee^{Us}-1-Us\bigr)\\
 &\ge 1-2bU-Us+\tfrac12(bU)^2>0,
\end{align*}
since $0<bU\le0.45$ and $Us\le(1/2-d)\ell<0.175$.
By \eqref{conditions}, $f(\ell)<M\sqrt\ell$ and $M\sqrt\ell>1.45$.
Since the secant slope is increasing, $f(s)\le 1+t^2(f(\ell)-1)$ for $t=\sqrt{s/\ell}\in(0,1]$. Hence
\begin{align*}
 \sqrt{s}(g(s)-M)&\le 1-t^2+(t^2-t)M\sqrt\ell\\
 &\le (1-t)(1-0.45t).
\end{align*}
In particular $g(\ell)<M$ by the strict bound for $f(\ell)$. Since $g(b)\le M$, the endpoint comparison gives $g\le M$ throughout $[\ell,n)$. Multiplication by $\ee^{-ds}\le1$ on the short chords proves the asserted bound, which also holds for $s\ge n$.

Using $\dd P(\xi)\le\omega_n(2\pi)^{-n}\dd\xi$, polar coordinates with $|\xi|=2aR\sqrt{\ell/n}\,t$, and \eqref{normal}, we bound the contribution of the correction by
\begin{align*}
 &\frac{c_n}{2\sqrt{n\ell}}\,nk(4\ell/n)^{n/2}
 \int_0^1t^{n-2}(1-t)(1-0.45t)\dd t\\
 &\qquad\le 0.289Hy^2\frac{0.55+1.45y}{1-y^2}<0.28y^2 .
\end{align*}
Indeed, the integral is $1/(n(n-1))-0.45/(n(n+1))$, $4c\ell<1$, and $c_n\le\sqrt{n/(2\pi)}$ by log-convexity of $\Gamma$. The quadratic $0.28(1-y^2)-0.289H(0.55+1.45y)$ has positive leading coefficient and negative discriminant.
\end{proof}

\section{Proof of Theorem~\ref{main}}\label{endfirst}
\subsection{Reduction to three scalar inequalities}
Fix $1\le k\le K_n$. By \eqref{chord}, \eqref{translate} and Lemma~\ref{major}, it suffices to prove \eqref{conditions} and to bound $CMQ_n(z_k)$ by $1-0.28y^2$.

To bound the factor $C$ in \eqref{chord}, consider the midpoint difference of $\log\Gamma$ on $[j,j+1]$ for $j>0$. Integrating twice, we obtain
\begin{align*}
 2\log\frac{\sqrt j\,\Gamma(j)}{\Gamma(j+1/2)}
 &=\log\Gamma(j+1)-2\log\Gamma(j+1/2)+\log\Gamma(j)\\
 &=\int_0^{1/2}\int_0^{1/2}(\log\Gamma)''(j+u+v)\dd u\dd v .
\end{align*}
For $\tau>0$, the trigamma series \cite[(5.15.1)]{DLMF} and termwise integration of nonnegative functions give
\[
 (\log\Gamma)''(\tau)=\sum_{m=0}^\infty\frac1{(\tau+m)^2}
 =\int_0^\infty\frac{s\ee^{-\tau s}}{1-\ee^{-s}}\dd s .
\]
Substituting this representation into the midpoint difference, we may integrate first in $u$ and $v$ by Tonelli's theorem. Each integration contributes a factor $(1-\ee^{-s/2})/s$, giving
\[
 \log\frac{\sqrt j\,\Gamma(j)}{\Gamma(j+1/2)}=\int_0^\infty\frac{\ee^{-js}}{2s}
 \frac{(1-\ee^{-s/2})^2}{1-\ee^{-s}}\dd s
 =\int_0^\infty\ee^{-js}\frac{\tanh(s/4)}{2s}\dd s\le\frac1{8j}.
\]
The inequality uses $\tanh v\le v$ for $v\ge0$. Using the gamma recurrence with $j=n/2$ gives
\begin{equation}\label{upperC}
 C\le C_*:=\frac{(1-y)\ee^{y/4}}{\sqrt{8\pi}}(1+2by)^{1/(2y)} .
\end{equation}

Applying Binet's formula \cite[(5.9.10)]{DLMF} at $j$ and using $\Gamma(1+j)=j\Gamma(j)$, we find that the remainder in $\log\Gamma(1+j)$ after
$(j+1/2)\log j-j+\tfrac12\log(2\pi)$ satisfies
\[
 2\int_0^\infty\frac{\arctan(t/j)}{\ee^{2\pi t}-1}\dd t
 \le \frac2j\int_0^\infty\frac{t}{\ee^{2\pi t}-1}\dd t=\frac1{12j},
\]
where expansion of $(\ee^{2\pi t}-1)^{-1}$ into exponentials and $\sum_{m\ge1}m^{-2}=\pi^2/6$ give the last equality.
Consequently, $\Gamma(1+n/2)\le\sqrt{\pi n}(n/(2\ee))^{n/2}\ee^{1/(6n)}$.
Substituting the frequency radius \eqref{normal} into \eqref{scales} and using $k\le K_n=yH(cn)^{n/2}$ with $c=0.5175$ and $H=1.7-3.5y$, we obtain
\begin{equation}\label{z}
 z_k\ge z:=\frac{\ee}4\sqrt{\frac{d(1+2by)}c}
 \exp\bigl(-y\log(\pi H)-y^2/3\bigr).
\end{equation}

Since $y\le1/5$, $b<h<2.3$, $H\ge1$ and $\pi^y\ge1+1.1y$, we have
\[
 0<z<0.35\frac{\sqrt{1+4.6y}}{1+1.1y}
 \le0.35\frac{\sqrt{1.92}}{1.22}<0.4 .
\]
Here $(1+4.6y)/(1+1.1y)^2$ is increasing on $[0,1/5]$, as its derivative has the sign of $2.4-5.06y$.
Thus $Q_n(z_k)\le Q_n(z)\le q(z)$ by monotonicity, \eqref{z} and the bound~\eqref{third} in Lemma~\ref{overlap}. Put
\[
 z_*=1/\sqrt8,\qquad q_*=q(z_*),\qquad \alpha=-z_*q'(z_*)/q_* .
\]
Since $q(v)>0$ and $(v\partial_v)^2q(v)<0$ for $0<v\le0.4$, the function $t\mapsto\log q(\ee^t)$ is concave for $t\le\log 0.4$. Its tangent at $\log z_*$ gives $q(z)\le q_*(z/z_*)^{-\alpha}$.

For $n\ge6$ we have $0<x=5/n\le5/6$. For the chord comparison, we regard $x$ as a real variable in $(0,1]$ and set $y=x/5$ and $n=5/x$. Writing the last factor of $W(h)$ as $(1-hy)^{(1-3y)/(2y)}$ extends the definition of $M$ to nonintegral $n$. The quantities $b,M,C_*,z$ and the three functions below extend continuously to $x=0$.
\begin{align*}
 \mathcal{L}&=\log\frac{M\sqrt\ell}{1.45},\qquad
 \mathcal{G}=\log\frac{M\sqrt\ell}{(1+\ell/b)^2\ee^{-U\ell}},\\
 \mathcal{T}&=\alpha\log(z/z_*)-\log\frac{q_* C_*M}{1-0.28y^2}.
\end{align*}
Positivity of $\mathcal{L}$ and $\mathcal{G}$ gives \eqref{conditions}, while $\mathcal{T}>0$ implies $C_*Mq(z)<1-0.28y^2$. We prove positivity at the two endpoints and then show that each function lies on or above its chord.

\subsection{Endpoint estimates}
Set $\mathcal{M}=M\sqrt\ell$, $D=(1+\ell/b)^2\ee^{-U\ell}$,
$Z=z/z_*$ and $S=q_*C_*M/(1-0.28y^2)$. We use
\[
 0.61708<q_*<0.617089,\qquad 0.570<\alpha<0.571 .
\]
With $m=(73/135)\sqrt{27/62}\,(3942/1903)^2$, the endpoint values are
\begin{align*}
 b(0)&=1.24,& M(0)&=\frac{64}9\sqrt{15/31}\,\ee^{-3/4},\\
 b(1)&=\frac{117986}{55053},& M(1)&=m\ee^{17/54}.
\end{align*}
Direct substitution yields
\begin{align*}
 1.621&<\mathcal{M}(0)<1.625, & D(0)&<1.620,\\
 1.456&<\mathcal{M}(1)<1.46, & 1.45&<D(1)<1.456 .
\end{align*}
Thus $\mathcal{L},\mathcal{G}$ are positive at the endpoints and their chord slopes
are less than $-0.09$ and $0.01$, respectively.

At $x=0$,
\[
 Z(0)=\ee\sqrt{d/(2c)}>0.98932,\qquad
 S(0)=q_*\frac{64\ee^{0.49}}{9\sqrt{248\pi/15}}
 <0.617089\cdot1.61060<0.993884.
\]
Here $17(2.71828)^2>128.34(0.98932)^2$,
$\ee^{0.49}<1.6323163$ and $\sqrt{248\pi/15}>7.207$.
At $x=1$, $J=1+2b(1)/5$ satisfies $1.85725<J<1.85726$ and
$1.5311<m<1.5313$. Hence
\[
 Z(1)=\frac{\ee^{74/75}}{\pi^{1/5}}\sqrt{\frac{dJ}{2c}}>1.058,\qquad
 S(1)=\frac{0.8q_*m\ee^{1/20+17/54}J^{5/2}}{0.9888\sqrt{8\pi}}
 <1.0326 .
\]
These estimates follow from $\ee^{74/75}>2.6822$,
$\pi^{1/5}<1.2573$, $\sqrt{dJ/(2c)}>0.49599$,
$\ee^{1/20+17/54}<1.44025$ and $J^{5/2}<4.701$.

For $-0.011\le t\le0.058$, we have $\alpha(1-\alpha)(1+t)^{\alpha-2}\le(0.989)^{-2}/4<0.26$. Thus $(1+t)^\alpha\ge1+\alpha t-0.13t^2$. Applying this at $t=-0.01068$ and $t=0.058$ gives
\begin{align*}
 Z(0)^\alpha&>1-0.571(0.01068)-0.13(0.01068)^2>0.993885>S(0),\\
 Z(1)^\alpha&>1+0.570(0.058)-0.13(0.058)^2>1.0326>S(1).
\end{align*}
Hence $\mathcal T(0),\mathcal T(1)>0$.
To bound the chord slope from above we also use $Z(1)<1.059$
and $S(1)>1.032$. Thus
\[
 0<\mathcal{T}(1)<0.571(0.059-0.059^2/2+0.059^3/3)
 -(0.032-0.032^2/2)<0.0015 .
\]
For the endpoint estimates we use $3.1415926<\pi<3.1415927$
and the Taylor sum through degree ten for $\ee^t$, whose error for
$0<t\le1.7$ is bounded by $t^{11}/(11!(1-t/12))$. Negative exponents
are handled by reciprocation.

\subsection{Comparison with the chord}
For $0<x<1$ and a power series $f=\sum_{j\ge0}f_jx^j$ with absolutely summable coefficients, set
$m_f=f(1)-f(0)$. The identity
\[
 \frac{f(x)-f(0)-m_fx}{x(1-x)}
 = f_1-m_f+x(f_1+f_2-m_f)
 -\sum_{j\ge4} f_j(x^2+\cdots+x^{j-2})
\]
shows that $f$ lies on or above its chord if $f_1,f_1+f_2\ge m_f$
and $f_j\le0$ for $j\ge4$.
Write $[x^j]f$ for the coefficient of $x^j$ in the Taylor series of $f$ at zero. For a polynomial $E$ with $E(0)=1$, write
$E(x)=\prod_i(1-\rho_i x)$ and $s_j(E)=\sum_i\rho_i^j$, with the reciprocal roots $\rho_i$ counted with multiplicity.
Then $[x^j]\log E=-s_j(E)/j$ for $j\ge1$.
For the polynomials used below, all reciprocal roots have modulus less than one, so the series converge absolutely on $[0,1]$.

Write $f\equiv g$ if $f-g$ is constant. Substitution of the polynomial factors gives
\begin{align*}
 \Psi&=\frac{17}{60w}+\left(\frac5{2x}+\frac12\right)\log V
             +\left(4-\frac5{2x}\right)\log w,\\
 \mathcal{L}&\equiv \Psi-2\log \mathcal{A}_1,\qquad
 \mathcal{G}\equiv \Psi-2\log \mathcal{A}_2-0.3\ell x,\\
 \mathcal{T}&\equiv-\mathcal{L}-\log(1-y)-y/4+\log(1-0.28y^2)\\
 &\quad-\alpha\bigl(y\log(\pi H)+y^2/3\bigr)
 +\left(\alpha/2-5/(2x)\right)\log\frac{P_0}{w\mathcal{A}_0}.
\end{align*}
For the linear and quadratic coefficients, direct expansion gives
\[
 -0.034<\mathcal{L}_1<-0.032,\quad -0.028<\mathcal{L}_2<-0.026,\qquad
 \mathcal{G}_1>0.018,\quad \mathcal{G}_2>0.003 .
\]
Indeed, $s_1(E)=-E'(0)$ and $s_2(E)=E'(0)^2-E''(0)$.
If $\gamma_j=[x^j]\log(P_0/(w\mathcal{A}_0))$, expansion through order three gives
$\gamma_1=0.496$, $0.051<\gamma_2<0.0515$ and $\gamma_3<0.0355$.
Using $\log(1.7\pi)<1.676$, we obtain
\begin{align*}
 \mathcal{T}_1&=-\mathcal{L}_1+0.15+\alpha(\gamma_1/2-\log(1.7\pi)/5)-5\gamma_2/2>0.003,\\
 \mathcal{T}_2&=-\mathcal{L}_2+0.0088+\alpha(\gamma_2/2+7/85-1/75)-5\gamma_3/2>-0.001 .
\end{align*}
In particular, $\mathcal T_1+\mathcal T_2>0.002>m_{\mathcal T}$, since $\mathcal T(0)>0$ and $\mathcal T(1)<0.0015$. The bounds for $\mathcal L$ and $\mathcal G$ likewise give both slope inequalities.

\subsection{Higher coefficients}
Write $E^\sharp(t)=t^{\deg E}E(1/t)$. Each of the following three reciprocal polynomials changes sign across every interval listed for it. These intervals account for all its roots.
\begin{align*}
 \mathcal{A}_0^\sharp &: (0.588,0.589),\quad (0.118,0.120),\\
 \mathcal{A}_1^\sharp &: (0.406,0.408),\quad (0.048,0.051),\\
 P_0^\sharp &: (0.47,0.478),\quad (-0.2,-0.18),\quad (0.03,0.04).
\end{align*}
The polynomial $\mathcal{A}_2^\sharp$ changes sign between $0.44$ and $0.45$.
By Vi\`ete's formulas, the sum of the other two roots lies between $0.104$ and $0.115$,
and their product lies between $0.0043$ and $0.0045$.
Hence they form a complex conjugate pair of modulus less than $0.07$.

For $j\ge4$ let $\kappa_j=5j/(2(j+1))\ge2$. Then
\[
 j\Psi_j=(17j/60-4)p^j+\kappa_jp^{j+1}
          -(\tfrac12+\kappa_jr)r^j.
\]
Consequently both $j\mathcal{L}_j$ and $j\mathcal{G}_j$ are bounded above by
\[
 -(1/2+2r)r^j+2(0.45)^j+4(0.07)^j+(17j/60)p^j<0.
\]
After division by $r^j$ each positive term decreases, so $j=4$ suffices.

For $\mathcal{T}$, omitting the nonpositive coefficients of $\log(1-0.28y^2)$
gives
\begin{align*}
 j\mathcal{T}_j&\le \kappa_j\bigl(r^{j+1}+s_{j+1}(P_0)-s_{j+1}(\mathcal{A}_0)-2p^{j+1}\bigr)\\
 &\quad+\tfrac12r^j-2s_j(\mathcal{A}_1)+(4-17j/60)p^j+0.2^j\\
 &\quad+\tfrac\alpha2(s_j(\mathcal{A}_0)+p^j-s_j(P_0))
       +\frac{\alpha j}{5(j-1)}(7/17)^{j-1}.
\end{align*}
The coefficient of $\kappa_j$ is negative because
$0.514^5+0.478^5+0.2^5+0.04^5<0.588^5$ and the comparison persists
for higher powers. Replace $\kappa_j$ by $2$ and group terms for each root.
Each root $\rho$ of $\mathcal{A}_0^\sharp$ contributes
$-(2\rho-\alpha/2)\rho^j$, and each root of $P_0^\sharp$ contributes
$(2\rho-\alpha/2)\rho^j$. Thus
\begin{align*}
 j\mathcal{T}_j\le{}&-0.89(0.588)^j+1.527(0.514)^j+0.671(0.478)^j\\
 &-2(0.406)^j+0.371(0.412)^j+2(0.2)^j=:E_j .
\end{align*}
Here $1/2+2r<1.527$ and $\alpha j(7/17)^{j-1}/(5(j-1))\le 0.371(0.412)^j$.
We discard the negative contribution of the smallest positive root of $P_0^\sharp$.
The negative root of $P_0^\sharp$ contributes at most $0.686(0.2)^j$ in absolute value,
the smaller root of $\mathcal A_0^\sharp$ contributes at most $0.05(0.12)^j$,
and the terms in $p^j$ contribute at most $4.286(0.1)^j$. For $j\ge4$,
\[
 0.686(0.2)^j+0.05(0.12)^j+4.286(0.1)^j<(0.2)^j,
\]
as is seen by dividing by $(0.2)^j$ and setting $j=4$.

Finally, $E_4<0$ and $E_j/(0.588)^j$ decreases with $j$. After division by $0.588^j$, the decrease
in the terms with bases $0.514$ and $0.478$ exceeds the
increase from the negative term with base $0.406$, since
\[
 1.527(0.514)^4(0.074)+0.671(0.478)^4(0.110)
 >2(0.406)^4(0.182).
\]
Dividing by $0.406^4$ shows that the comparison persists for $j\ge4$.

Thus $\mathcal T_j<0$ for every $j\ge4$. The chord comparison now gives $\mathcal L,\mathcal G,\mathcal T>0$ on $[0,1]$.
\begin{proof}[Proof of Theorem~\ref{main}]
Lemma~\ref{major}, \eqref{upperC} and the three scalar inequalities give
\[
 \frac{k\Tr(A^2)}{(\Tr A)^2}
 =C\E_P W(s)< C_*Mq(z)+0.28y^2<1 ,
\]
where $A$ denotes the operator of Lemma~\ref{index} for the uniform probability measure on $a\mathbb S^{n-1}$. That lemma yields $\mu_k(\Om)<R^2$ when $|\Om|=\omega_n$. Dilation gives the claimed bound for arbitrary volume.
\end{proof}

\section{The Neumann eigenvalue \texorpdfstring{$\mu_3$}{at index three} and unions of balls}\label{triangle}
Throughout Sections~\ref{triangle} and~\ref{proofthree}, we fix $n\ge2$, set $\lambda=\mu_1(B)$, and work with real-valued functions.
The constants $c,C>0$ depend only on $n$ and may vary from line to line.

\begin{figure}[!ht]
\centering
\begin{tikzpicture}[font=\small,scale=1.04,line cap=round]
\begin{scope}[shift={(0,-.22)}]
\draw[thin] (90:1.65)--(210:1.65)--(330:1.65)--cycle;
\foreach \ang/\idx in {90/1,210/2,330/3}{
 \draw[densely dotted] (0,0)--(\ang:1.65);
 \fill (\ang:1.65) circle(1.2pt) node[shift={(\ang:.29)}] {$c_{\idx}$};
 \draw[->,thick] (\ang:1.65)--++({\ang+90}:.83) node[shift={({\ang+90}:.25)}] {$e_{\idx}$};
}
\foreach \ang in {30,150,270}{
 \draw[dashed] (0,0)--(\ang:1.52);
 \draw[very thick] (\ang:.57)--(\ang:1.08);
}
\fill (0,0) circle(1pt);
\end{scope}
\begin{scope}[shift={(5.2,0)}]
\draw (30:1.65) arc (30:330:1.65);
\draw[dashed] (330:1.65) arc (-30:30:1.65);
\fill[black!10] (.82,-.61) rectangle (1.429,.61);
\fill[black!25] (30:1.65) arc (150:210:1.65) --cycle;
\draw[dotted,thick] (30:1.65) arc (150:210:1.65);
\draw[thin] (1.429,-.61)--(.82,-.61)--(.82,.61)--(1.429,.61);
\draw (30:1.65)--(330:1.65);
\draw[very thick] (1.429,-.61)--(1.429,.61);
\draw[->] (0,0)--node[below,pos=.42] {$\delta$}(1.429,0);
\draw[->] (1.429,0)--(2.15,0) node[right] {$\nu$};
\fill (0,0) circle(1pt) node[left] {$0$};
\fill (1.429,.43) circle(1pt) node[right,xshift=6pt] {$\delta\nu+z$};
\fill (1.429,-.43) circle(1pt) node[right,xshift=6pt] {$\delta\nu-z$};
\end{scope}
\end{tikzpicture}
\caption{Reflection in a bisector sends $e_i$ to $-e_j$ (left). The schematic on the right shows a single cut with outward unit normal $\nu$ at distance $\delta$ from the origin in ball coordinates. The dark region is the reflection of the missing cap across the cut. The two marked points on the base of the cylinder are equidistant from the origin.}
\label{fig:triangle}
\end{figure}
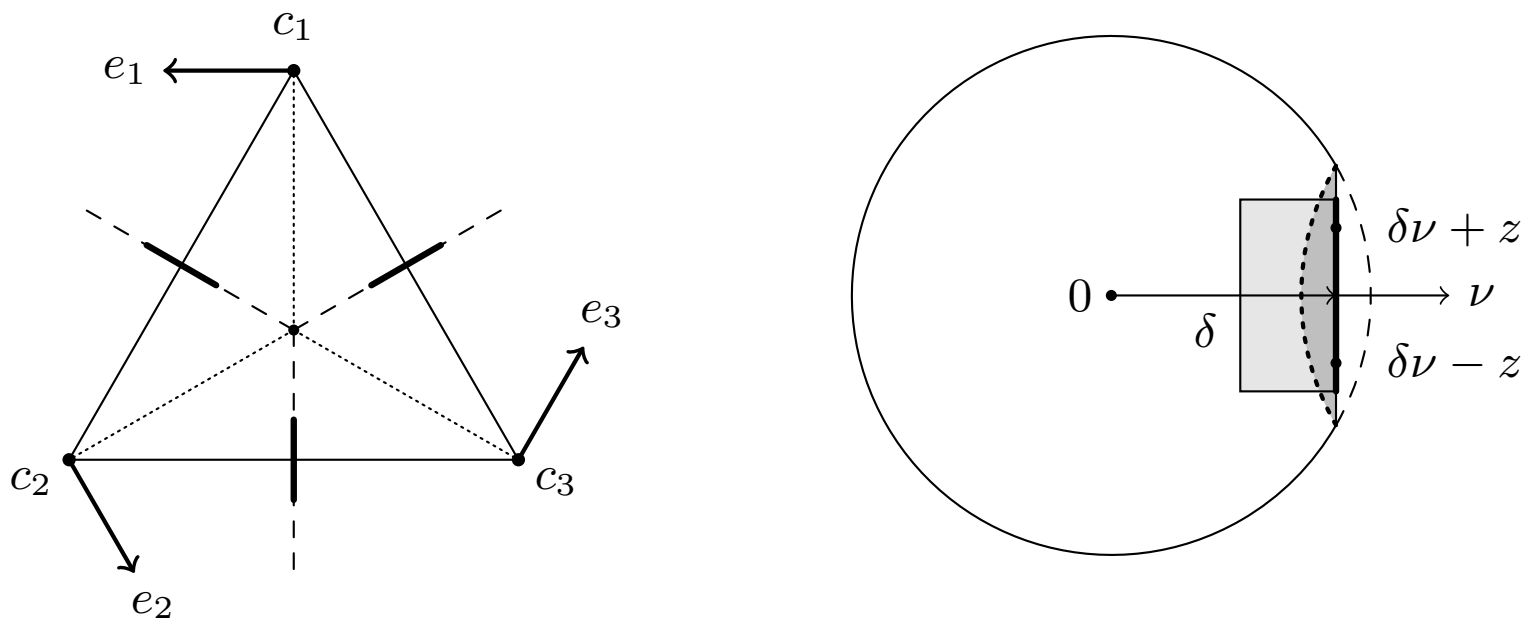

The construction joins three slightly elongated balls along flat sections (Figure~\ref{fig:triangle}). Before truncation, we pull the Dirichlet form on each ellipsoid back to the unit ball. For a fixed first nonconstant Neumann eigenfunction of the ball, we then study how the resulting energy varies with the elongation parameter $t$. At $t=0$, the energy derivative is negative for modes parallel to the axis of elongation and positive for modes perpendicular to it. The matching conditions across the three interfaces bound the axial components in terms of the remainders in the mode decomposition.

\subsection{From three equal balls to a connected domain}
We first determine the value that a connected domain must exceed.

\begin{lemma}\label{optimalballs}
Let $B$ be the unit ball and $\lambda=\mu_1(B)$. If $U$ is a finite disjoint union of balls in $\R^n$ of total volume $V$, then
\[
 \mu_3(U)\le (3\omega_n/V)^{2/n}\lambda .
\]
Three balls of equal volume attain equality.
\end{lemma}
\begin{proof}
To control the volume of each component by the number of its eigenvalues below a common threshold, we first prove the unit ball estimates
\begin{equation}\label{ballindices}
 \mu_j(B)\le j^{2/n}\lambda\qquad (j=1,2,3).
\end{equation}
The first positive eigenvalue has multiplicity $n$ \cite{W}. It remains to treat $j=3$ in dimension two.

Let $g$ be the positive radial factor of a first nonconstant Neumann eigenfunction of angular order one on the unit disk. It satisfies
\[
 -(rg')'+g/r=\lambda rg,\qquad g(0)=g'(1)=0.
\]
Take $h(r)=r-2r^3/5+r^5/25$. Then $h(0)=h'(1)=0$ and
\[
 -(rh')'+h/r-\tfrac{16}{5}rh
 =\tfrac{8}{125}r^4(5-2r^2)>0\qquad(0<r\le1).
\]
Multiplication by $g$ and integration by parts give
$(\lambda-16/5)\int_0^1 rgh\dd r>0$, and hence $\lambda>16/5$, since $h(r)=r(1-r^2/5)^2>0$ on $(0,1]$.

For the upper bound on $\mu_3(B)$, adjoin $f(r)\cos(2\theta)$ with $f(r)=r^2-r^4/2$ to the constant, $g(r)\cos\theta$, and $g(r)\sin\theta$. Angular orthogonality diagonalizes both forms on this four-dimensional space. The additional Rayleigh quotient is
\[
 \frac{\int_0^1(r(f')^2+4f^2/r)\dd r}{\int_0^1rf^2\dd r}
 =\frac{5/8}{1/15}=\frac{75}{8}<\frac{48}{5}<3\lambda .
\]
The largest Rayleigh quotient on this subspace is $\max\{\lambda,75/8\}<3\lambda$. The min--max principle \cite[eq.~(4.3)]{Lau} now gives \eqref{ballindices}.

Let $U$ be a finite disjoint union of balls of radii $R_i$ and total volume $V$. If $\tau=\mu_3(U)>0$, let $m_i$ count the eigenvalues of the $i$th ball strictly below $\tau$, including zero. The spectrum of $U$ is the multiset union of the component spectra, so $m_i\ge1$ and $\sum_i m_i\le3$.

On the $i$th ball, the eigenvalue of index $m_i$ is at least $\tau$. After scaling to the unit ball, we obtain from \eqref{ballindices}
\[
 \tau R_i^2\le\mu_{m_i}(B)\le m_i^{2/n}\lambda.
\]
Raising the bound for $R_i^2$ to the power $n/2$ and summing over the components yields
\[
 \frac V{\omega_n}=\sum_i R_i^n
 \le\left(\frac{\lambda}{\tau}\right)^{n/2}\sum_i m_i
 \le3\left(\frac{\lambda}{\tau}\right)^{n/2}.
\]
This proves the asserted upper bound, which also holds when $\tau=0$. Three equal balls attain it, since their zero eigenvalue has multiplicity three.
\end{proof}

To exceed the value in Lemma~\ref{optimalballs}, we deform three equal balls and join them along the perpendicular bisectors of the segments between their centers.

Let $r_1,r_2,r_3$ be the vertices of an equilateral triangle inscribed in the unit circle of a two-dimensional coordinate plane, centered at the origin. Fix an orientation of this plane and rotate each $r_i$ through $+\pi/2$ to obtain $e_i$. For $i=1,2,3$ and $0<\varepsilon<1$, put
\begin{equation}\label{deform}
 d=1-\varepsilon^2,\qquad c_i=\frac{2d}{\sqrt3}r_i,\qquad
 t=\varepsilon^{n+1/2},\qquad A_i=\exp(tM_i),\quad
 M_i=ne_i\otimes e_i-I.
\end{equation}
Here $(v\otimes w)x=(w\cdot x)v$. The centers are at mutual distance $2d$. Each $A_i$ stretches the tangent direction $e_i$ by $\ee^{(n-1)t}$ and contracts its orthogonal complement by $\ee^{-t}$, preserving volume.

In each ellipsoid, retain the points that are closer to its center than to either of the other two centers.
\begin{equation}\label{joinedset}
 \Om_i=(c_i+A_iB)\cap\{x:|x-c_i|<|x-c_j|\text{ for all }j\ne i\},
 \qquad \Om_\varepsilon=\operatorname{int}\bigcup_{i=1}^3\overline{\Om_i}.
\end{equation}

For $i\ne j$, let $\nu_{ij}=(c_j-c_i)/(2d)$. The perpendicular bisector of $[c_i,c_j]$ passes through the origin. Reflection in this hyperplane,
\[
 R_{ij}=I-2\nu_{ij}\otimes\nu_{ij},
\]
sends $r_i$ to $r_j$ and $e_i$ to $-e_j$. Hence, $A_j=R_{ij}A_iR_{ij}$ and $R_{ij}\Om_i=\Om_j$. In the coordinates of the unit ball,
\begin{equation}\label{cuts}
 D_i=A_i^{-1}(\Om_i-c_i)
 =B\cap\bigcap_{j\ne i}\{x:x\cdot A_i\nu_{ij}<d\}.
\end{equation}
In particular, $R_{ij}D_i=D_j$.

For sufficiently small $\varepsilon>0$, the joining faces in ball coordinates are disks of radius comparable to $\varepsilon$. Their images in physical coordinates are sections of ellipsoids. Here and below, a disk in a hyperplane is an $(n-1)$-dimensional ball.

The cuts remove caps of volume at most $C\varepsilon^{n+1}$. In Lemma~\ref{matchthree}, recovering the mode coefficients from the face averages and first moments introduces a factor $\varepsilon^{-n}$ in the squared estimate. Choosing $t$ as the geometric mean of $\varepsilon^{n+1}$ and $\varepsilon^n$ makes both $\varepsilon^{n+1}/t$ and $t\varepsilon^{-n}$ equal to $\sqrt\varepsilon$.

\begin{samepage}
\begin{lemma}\label{joined}
For all sufficiently small $\varepsilon>0$, the set $\Om_\varepsilon$ in \eqref{joinedset} is a bounded connected Lipschitz domain and
\begin{equation}\label{caploss}
 |B\setminus D_i|\le C\varepsilon^{n+1},\qquad
 3\omega_n-C\varepsilon^{n+1}\le|\Om_\varepsilon|\le3\omega_n.
\end{equation}
Each flat face of $D_i$ contains a concentric disk of radius $\varepsilon/2$ whose open inward normal cylinder of height $\varepsilon/2$ lies in $D_i$.
\end{lemma}
\end{samepage}
\begin{proof}
In ball coordinates, the cutting plane for $D_i$ towards $j$ has outward unit normal $\nu=A_i\nu_{ij}/|A_i\nu_{ij}|$. Its distance $\delta=d/|A_i\nu_{ij}|$ from the origin satisfies
\[
 1-2\varepsilon^2\le d\ee^{-(n-1)t}\le\delta\le d\ee^t
 \le 1-\varepsilon^2/2,
\]
since $t/\varepsilon^2\le\sqrt\varepsilon$ and $n$ is fixed. The two outward unit normals converge to directions making an angle of $\pi/3$. Thus, the caps are disjoint for small $\varepsilon$, and their heights and base radii are at most $2\varepsilon^2$ and $2\varepsilon$, respectively. Since $\det A_i=1$, the cap volume bound gives \eqref{caploss}.

For $z\perp\nu$, $|z|<\varepsilon/2$, and $0<s<\varepsilon/2$, the bounds on the cut distance give
\[
 |(\delta-s)\nu+z|^2\le\delta^2+\varepsilon^2/4<1.
\]
The cylinder lies within $2\varepsilon$ of $\nu$, hence strictly inside the other half-space for small $\varepsilon$.

Since the two closed caps of each ball are disjoint, no point belongs to all three closed pieces. Indeed, such a point would lie on both cutting planes of each piece. By reflection, every point in the relative interior of a common face has a neighborhood filled by the two adjacent closed pieces. Thus, the relative interiors of the faces lie in $\Om_\varepsilon$ and join the three convex pieces, proving connectedness.

Since $\delta<1$, the cutting plane intersects the unit sphere transversely. The invertible affine map to the ellipsoid preserves transversality. At each point on the rim of a face, the outward unit normals to the two ellipsoids have the same nonzero projection onto the cutting plane by reflection. In the direction of this projection, the two surfaces are smooth graphs on opposite sides of the plane, with the same boundary values. Their union is a Lipschitz graph. Away from the rims the outer boundary is smooth.
\end{proof}

\subsection{Energy on the truncated balls}
Lemma~\ref{joined} bounds the volume removed by the cuts defining $D_i$ in \eqref{cuts}. To compare this loss with the change in energy, we first examine how elongation acts on the first modes of the ball. By Weinberger's description \cite{W} (see also \cite{BH}), these modes have the form
\begin{equation}\label{firstmode}
 \phi_a(x)=g(|x|)\,a\cdot x/|x|,\quad x\ne0,\quad a\in\R^n,\quad g(1)=1,\quad g'(1)=0,
\end{equation}
where $g=g_n$ is the radial factor. Setting $\phi_a(0)=0$ gives a smooth extension across the origin. On the sphere, $\nabla\phi_a(\theta)=a-(a\cdot\theta)\theta$.

\begin{lemma}\label{modevariation}
For every symmetric trace-free matrix $M$ and every $a\in\R^n$, we have the identity
\begin{equation}\label{variation}
 -2\int_B\nabla\phi_a\cdot M\nabla\phi_a
 =-\beta\,a\cdot Ma,\qquad
 \beta=\frac{2\omega_n(1+\lambda)}{n+2}.
\end{equation}
\end{lemma}
\begin{proof}
Apply the divergence theorem on $B$ to the vector field
$(|\nabla\phi_a|^2-\lambda\phi_a^2)Mx-2(Mx\cdot\nabla\phi_a)\nabla\phi_a$.
The eigenvalue equation gives the left side, and the Neumann condition reduces the boundary integral to
\[
 \int_{\partial B}\bigl(|a|^2-(1+\lambda)(a\cdot\theta)^2\bigr)
                      (\theta\cdot M\theta)\dd S .
\]
The integral of $\theta\cdot M\theta$ vanishes by the divergence theorem, since $\operatorname{tr}M=0$. Applying the same theorem to $(a\cdot x)^2 Mx$ turns the remaining surface integral into a second moment of the ball,
\[
 \int_{\partial B}(a\cdot\theta)^2(\theta\cdot M\theta)\dd S
 =2\int_B(a\cdot x)(Ma\cdot x)\dd x
 =\frac{2\omega_n}{n+2}a\cdot Ma .
\]
The last equality follows from rotational symmetry and $\int_B|x|^2\dd x=n\omega_n/(n+2)$. Substitution gives \eqref{variation}.
\end{proof}

Lemma~\ref{modevariation} determines the contribution of the first modes. To control the orthogonal remainder, we show that the spectral gap above $\lambda$ persists uniformly as the caps shrink.

\begin{lemma}\label{gaplemma}
Let $D_i$ be the truncated ball in \eqref{cuts} and $\phi_a$ the first mode in \eqref{firstmode}. There exists $c>0$ such that, for all sufficiently small $\varepsilon>0$ and each $i$, every real-valued $w\in H^1(D_i)$ orthogonal in $L^2(D_i)$ to $1$ and to all $\phi_a$ satisfies
\begin{equation}\label{cutgap}
 \int_{D_i}(|\nabla w|^2-\lambda w^2)\ge c\|w\|_{H^1(D_i)}^2 .
\end{equation}
\end{lemma}
\begin{proof}
The radial map $\Phi(r\theta)=r\rho(\theta)\theta$ from $B$ onto $D_i$ satisfies
\[
 \rho(\theta)^{-1}=\max\{1,\ \theta\cdot A_i\nu_{ij}/d:j\ne i\}.
\]
On any active cut, the squared tangential gradient of the corresponding linear function on the sphere is at most $|A_i\nu_{ij}|^2/d^2-1\le C\varepsilon^2$.
Set $\Phi(0)=0$. The bounds on the cut distances imply $1-C\varepsilon^2\le\rho\le1$, and the gradient estimate gives $\|\nabla_{\mathbb S^{n-1}}\rho\|_\infty\le C\varepsilon$. For almost every $x=r\theta\ne0$, differentiation gives
\[
 D\Phi(x)=\rho(\theta)I+\theta\otimes\nabla_{\mathbb S^{n-1}}\rho(\theta).
\]
Since the tangential gradient is orthogonal to $\theta$, the matrix determinant lemma gives $\det D\Phi(x)=\rho(\theta)^n$. Thus, $1-C\varepsilon^2\le\det D\Phi\le1$ and $\|D\Phi-I\|_\infty\le C\varepsilon$. The map and its inverse are Lipschitz, since both are radial extensions of Lipschitz maps on the sphere, with radial factors $\rho$ and $1/\rho$, respectively.

By the change of variables and chain rule for bi-Lipschitz maps \cite[Theorems~30 and~31]{Haj}, $f=w\circ \Phi$ belongs to $H^1(B)$ and $\nabla f=(D\Phi)^T((\nabla w)\circ \Phi)$ almost everywhere.

For each $L^2(B)$-unit vector $\psi$ in the span of the constant and first modes, $\|\psi\|_{C^1(\overline B)}\le C$ by finite dimensionality. Changing variables in $\int_{D_i}w\psi=0$ gives $\int_B f\,(\psi\circ\Phi)\det D\Phi=0$. Since $|\Phi(x)-x|\le C\varepsilon^2$, it follows that
\[
 \left|\int_B f\psi\right|
 =\left|\int_B f\bigl[\psi-(\psi\circ\Phi)\det D\Phi\bigr]\right|
 \le C\varepsilon^2\|f\|_{L^2(B)} .
\]

By the preceding estimate, the squared norm of the projection of $f$ onto the constant and first modes is at most $C\varepsilon^4\|f\|_{L^2(B)}^2$. By the weak eigenvalue equations on $B$, the two components of $f$ are also orthogonal for the Dirichlet form. On the orthogonal complement, the min--max principle \cite[Section~4]{Lau} bounds the Rayleigh quotient below by $\mu_{n+1}(B)$. Combining this spectral gap with the bound on $D\Phi$, we obtain
\[
 (1+C\varepsilon)\int_{D_i}|\nabla w|^2
 \ge\int_B|\nabla f|^2
 \ge\mu_{n+1}(B)(1-C\varepsilon^4)\int_B f^2 .
\]
Since $\int_B f^2\ge\int_{D_i}w^2$ and $\mu_{n+1}(B)>\lambda$, the quotient on $D_i$ is bounded below by some fixed $\lambda_*>\lambda$. This proves \eqref{cutgap} with $c=(\lambda_*-\lambda)/(1+\lambda_*)$.
\end{proof}

The next estimate combines the variation formula in Lemma~\ref{modevariation} with the gap in Lemma~\ref{gaplemma}. Let $u\in H^1(\Om_\varepsilon)$ satisfy
\begin{equation}\label{piecemeans}
 \int_{\Om_i}u=0\qquad(i=1,2,3).
\end{equation}
In $L^2(D_i)$, project $u(c_i+A_i x)$ onto the span of $1$ and the restrictions to $D_i$ of the first nonconstant Neumann eigenfunctions of $B$. By \eqref{piecemeans}, the projection has mean zero. We can therefore write
\begin{equation}\label{splitmode}
 u(c_i+A_i x)=\phi_{a_i}(x)-\frac1{|D_i|}\int_{D_i}\phi_{a_i}(y)\dd y+w_i(x),
 \qquad w_i\perp 1,\quad w_i\perp\phi_a\quad(a\in\R^n).
\end{equation}
The vectors $a_i$ are unique because no nonzero first mode is constant on a ball about zero.
We measure the size of the first modes and the $H^1$ norm of the remainders by
\begin{equation}\label{modesizes}
 S=\sum_i|a_i|^2,\qquad \mathcal{E}=\Bigl(\sum_i\|w_i\|_{H^1(D_i)}^2\Bigr)^{1/2}.
\end{equation}

\begin{lemma}\label{energythree}
Suppose that $u\in H^1(\Om_\varepsilon)$ satisfies \eqref{piecemeans}. Let $S,\mathcal{E}$ be as in \eqref{modesizes} and $\beta$ as in \eqref{variation}. For sufficiently small $\varepsilon>0$, we have
\begin{equation}\label{piececoeff}
 \int_{\Om_\varepsilon}u^2\le CS+\mathcal{E}^2 .
\end{equation}
The shifted Neumann form satisfies
\begin{align}
 \int_{\Om_\varepsilon}(|\nabla u|^2-\lambda u^2)
 &\ge \beta t\left(S-n\sum_i(a_i\cdot e_i)^2\right)
 +c\mathcal{E}^2-C\varepsilon^{n+1}S .\label{pieces}
\end{align}
\end{lemma}
\begin{proof}
Subtracting the mean and using orthogonality, we find
\[
 \int_{\Om_i}u^2=\int_{D_i}\phi_{a_i}^2
 -\frac{1}{|D_i|}\left(\int_{D_i}\phi_{a_i}\right)^2+\int_{D_i}w_i^2
 \le C|a_i|^2+\int_{D_i}w_i^2 .
\]
Summing proves \eqref{piececoeff}.

In ball coordinates, the gradient form has matrix $A_i^{-2}$. The supporting line of the exponential at zero, applied to each principal direction, gives the quadratic form inequality
\[
 A_i^{-2}=\exp(-2tM_i)\ge I-2tM_i .
\]
Centering the first mode leaves its gradient unchanged and does not increase its squared norm. By \eqref{caploss} and the bound $\|\phi_{a_i}\|_{C^2(\overline B)}\le C|a_i|$, extending the integrals from $D_i$ to $B$ changes the energy of the uncentered mode by at most $C\varepsilon^{n+1}|a_i|^2$. On the full ball, the eigenvalue equation gives $\int_B(|\nabla\phi_{a_i}|^2-\lambda\phi_{a_i}^2)=0$, and Lemma~\ref{modevariation} gives
\[
 -2t\int_B\nabla\phi_{a_i}\cdot M_i\nabla\phi_{a_i}
 =\beta t\bigl(|a_i|^2-n(a_i\cdot e_i)^2\bigr).
\]
Lemma~\ref{gaplemma} and $\|A_i^{-2}-I\|\le Ct$ bound the energy of $w_i$ from below by $c\|w_i\|_{H^1(D_i)}^2$.

To estimate the mixed term, reflect each missing cap across its base. For a cut with outward unit normal $\nu$ at distance $\delta$ from the origin, reflection fixes the center $\delta\nu$ of the base. For a point $x$ in the interior of the cap, its reflection $x^*$ satisfies
\[
 |x^*|^2=|x|^2-4\delta(x\cdot\nu-\delta)<1,\qquad
 |x^*-\delta\nu|^2=|x-\delta\nu|^2\le1-\delta^2\le4\varepsilon^2 .
\]

Thus, the ball of radius $2\varepsilon$ about each base center contains both the cap and its reflection. The distance between the two base centers tends to one, since the centers converge to unit vectors forming an angle of $\pi/3$. These two balls are disjoint for small $\varepsilon$. Each reflected cap therefore lies inside $B$, on the inner side of its own cut and outside the other cap. In particular, the reflected caps are disjoint subsets of $D_i$ up to their boundaries.

Extend $w_i$ across each base by the affine reflection across that base. This reflection fixes the base pointwise, so the traces agree there by smooth approximation and the trace theorem \cite{LP}. Integrating by parts on each piece against a test function in $C_c^\infty(B)$, we see that the interface terms cancel because the traces agree and the outward normals are opposite. Thus, the extension $\widetilde w_i$ belongs to $H^1(B)$. Since the reflections are isometries,
$\|\widetilde w_i\|_{H^1(B\setminus\overline{D_i})}\le\|w_i\|_{H^1(D_i)}$.

Testing the equation for $\phi_{a_i}$ on $B$ with $\widetilde w_i$ gives
\begin{align*}
 &\int_{D_i}(\nabla\phi_{a_i}\cdot\nabla w_i-\lambda\phi_{a_i}w_i)\\
 &\qquad=-\int_{B\setminus D_i}
  (\nabla\phi_{a_i}\cdot\nabla\widetilde w_i-\lambda\phi_{a_i}\widetilde w_i).
\end{align*}
By Cauchy--Schwarz and \eqref{caploss}, the absolute value is at most
$C\varepsilon^{(n+1)/2}|a_i|\|w_i\|_{H^1(D_i)}$. Replacing $I$ by $A_i^{-2}$ in the gradient term on $D_i$ adds at most $Ct|a_i|\|w_i\|_{H^1(D_i)}$. The constant term in \eqref{splitmode} is orthogonal to $w_i$ in $L^2(D_i)$.
Since $t^2\le\varepsilon^{n+1}$, Young's inequality absorbs the mixed terms into half the lower bound for the remainder energy and an error bounded by $C\varepsilon^{n+1}S$. This proves \eqref{pieces}.
\end{proof}

\subsection{Matching by reflection}
The equality of the traces of $u$ on each interface controls the negative term in \eqref{pieces}. We retain the mean conditions \eqref{piecemeans} and first compare the modes on opposite sides of a single face.

\begin{lemma}\label{matchthree}
Suppose that $u\in H^1(\Om_\varepsilon)$ satisfies \eqref{piecemeans}. With $a_i$ and $\mathcal{E}$ as in \eqref{splitmode} and \eqref{modesizes}, let $R_{ij}$ denote reflection in the perpendicular bisector of $[c_i,c_j]$. For all sufficiently small $\varepsilon>0$, the mode coefficients satisfy
\begin{equation}\label{facebound}
 \sum_{i<j}|a_i-R_{ij}a_j|^2\le C\varepsilon^{-n}\mathcal{E}^2 .
\end{equation}
\end{lemma}
\begin{proof}
Fix $i\ne j$ and let $p=a_i-R_{ij}a_j$. In ball coordinates, the face of $D_i$ towards $j$ has outward unit normal $\nu=A_i\nu_{ij}/|A_i\nu_{ij}|$ and lies in the plane $x\cdot\nu=\delta$, where $\delta=d/|A_i\nu_{ij}|$. On this face, the point $c_i+A_i x$ is fixed by $R_{ij}$. Applying the reflection, we obtain
\[
 c_i+A_i x=c_j+A_j R_{ij}x .
\]

Since $\Om_\varepsilon$ is Lipschitz, restrictions of functions in $C_c^\infty(\R^n)$ approximate $u$ in $H^1(\Om_\varepsilon)$. Their traces agree on the common face. Continuity of the trace on each Lipschitz piece \cite{LP} gives the same conclusion for $u$.

Since $\phi_{a_j}(R_{ij}x)=\phi_{R_{ij}a_j}(x)$ and $R_{ij}D_i=D_j$, reflection also preserves the averages of the corresponding modes. Subtracting their means therefore commutes with reflection. Thus, for almost every point of the disk
$\Gamma_{ij}=\{\delta\nu+z:z\perp\nu,\ |z|<\varepsilon/2\}$,
\begin{equation}\label{facetrace}
 \phi_p(x)-\frac1{|D_i|}\int_{D_i}\phi_p(y)\dd y
 =w_j(R_{ij}x)-w_i(x).
\end{equation}

For $r=\varepsilon/2$, let $Q_r$ denote the inward cylinder of Lemma~\ref{joined} with base $\Gamma_{ij}$. On this cylinder, we use the coordinates
\[
 x=(\delta-s)\nu+z,\qquad 0<s<r,\quad z\perp\nu,\quad |z|<r .
\]
Define $f(s,z)=w_j(R_{ij}x)-w_i(x)$. Since the cylinder is mapped into $D_j$ by the isometry $R_{ij}$, we have $\|f\|_{H^1(Q_r)}\le2\mathcal{E}$. On the base, with $p_T=p-(p\cdot\nu)\nu$, the mode has the form
\[
 \phi_p(\delta\nu+z)=
 \frac{g(|\delta\nu+z|)}{|\delta\nu+z|}
 \bigl(\delta\,p\cdot\nu+p_T\cdot z\bigr).
\]
The factor $g(|\delta\nu+z|)/|\delta\nu+z|$ is even in $z$ and lies between $1/2$ and $2$ for small $\varepsilon$.

To estimate the normal component, we first bound the average of the trace $f(0,\cdot)$ over the base. For almost every $z$ with $|z|<r$, integration along the corresponding generator of the cylinder gives
\[
 f(0,z)=\int_0^r\left(\frac{f(s,z)}r-
       (1-s/r)\partial_s f(s,z)\right)\dd s .
\]
By Cauchy--Schwarz, the absolute value of the mean of $f(0,\cdot)$ over the disk is at most $Cr^{-n/2}\mathcal{E}$.

The tangential term is odd in $z$ and therefore vanishes upon averaging over the disk. In the resulting average of $\phi_p$, the coefficient of $p\cdot\nu$ is at least $\delta/2$. Since $\int_B\phi_p=0$, \eqref{caploss} bounds the mean of $\phi_p$ on $D_i$ in absolute value by $C\varepsilon^{n+1}|p|$. Averaging \eqref{facetrace} over the disk, we obtain
\[
 |p\cdot\nu|\le Cr^{-n/2}\mathcal{E}+C\varepsilon^{n+1}|p|.
\]

The first moment of the trace isolates the tangential component. We multiply the identity for $f(0,z)$ by $z$ and integrate over the base. On each parallel disk, the function $(r^2-|z|^2)/2$ vanishes on the rim and has gradient $-z$. Integration by parts therefore gives
\begin{align*}
 \int_{|z|<r}z f(0,z)\dd z
 =\int_0^r\int_{|z|<r}\left(
 \frac{r^2-|z|^2}{2r}\nabla_z f
 -(1-s/r)z\,\partial_s f\right)\dd z\dd s .
\end{align*}
The two integral identities for the trace and its first moment extend from smooth functions to $H^1(Q_r)$ by density and continuity of the trace on the cylinder \cite{LP}. The right-hand side has norm at most $Cr^{1+n/2}\mathcal{E}$, since both weights are bounded by $r$.

On the left, the constant and the normal term in \eqref{facetrace} disappear by symmetry. Taking the scalar product with $p_T$ and using the lower bound $1/2$ for the radial factor reduces the estimate to the second moment of the disk. Rotational symmetry gives
\[
 \frac{\omega_{n-1}r^{n+1}}{2(n+1)}|p_T|^2
 =\frac12\int_{|z|<r}(p_T\cdot z)^2\dd z
 \le Cr^{1+n/2}\mathcal{E}|p_T| .
\]
Thus, $|p_T|\le Cr^{-n/2}\mathcal{E}$. Combining the two bounds and absorbing $C\varepsilon^{n+1}|p|$ proves $|p|\le C\varepsilon^{-n/2}\mathcal{E}$. Squaring and summing over the three faces yields \eqref{facebound}.
\end{proof}

The sign change $R_{ij}e_i=-e_j$ allows us to control the axial components by the three differences in Lemma~\ref{matchthree}.

\begin{lemma}\label{oddcycle}
Let $e_i$ be the unit tangent vectors at the vertices $r_i$ and $R_{ij}$ the reflections of Lemma~\ref{matchthree}. For any $a_1,a_2,a_3\in\R^n$, we have
\[
 \sum_{i=1}^3(a_i\cdot e_i)^2\le\sum_{i<j}|a_i-R_{ij}a_j|^2 .
\]
\end{lemma}
\begin{proof}
Set $\alpha_i=a_i\cdot e_i$. The relation $R_{ij}e_i=-e_j$ implies
$\alpha_i+\alpha_j=(a_i-R_{ij}a_j)\cdot e_i$. On expanding the three squared sums, each $\alpha_i^2$ occurs twice, and each cross term $2\alpha_i\alpha_j$ once. Hence
\[
 \sum_i\alpha_i^2
 \le\sum_i\alpha_i^2+\left(\sum_i\alpha_i\right)^2
 =\sum_{i<j}(\alpha_i+\alpha_j)^2
 \le\sum_{i<j}|a_i-R_{ij}a_j|^2 .
\qquad\qedhere
\]
\end{proof}

\section{Proof of Theorem~\ref{three}}\label{proofthree}
With $t=\varepsilon^{n+1/2}$ as in \eqref{deform}, the volume loss in \eqref{caploss} is bounded by $Ct\sqrt\varepsilon$. We show that the gain in $\mu_3$ is at least $ct$.

\begin{proof}
Let $\Om_\varepsilon$ be the domain of Lemma~\ref{joined}. Recall that $\lambda=\mu_1(B)$. For every $u\in H^1(\Om_\varepsilon)$ satisfying \eqref{piecemeans}, we use the decomposition \eqref{splitmode} and the quantities $S,\mathcal{E}$ in \eqref{modesizes}. Lemmas~\ref{matchthree} and~\ref{oddcycle} give
\[
 \sum_i(a_i\cdot e_i)^2\le C\varepsilon^{-n}\mathcal{E}^2.
\]
Substituting the estimate for $\sum_i(a_i\cdot e_i)^2$ into \eqref{pieces} of Lemma~\ref{energythree} and using
$t\varepsilon^{-n}=\sqrt\varepsilon$ and $\varepsilon^{n+1}=t\sqrt\varepsilon$, we obtain
\begin{align*}
 \int_{\Om_\varepsilon}(|\nabla u|^2-\lambda u^2)
 &\ge t(\beta-C\sqrt\varepsilon)S+(c-C\sqrt\varepsilon)\mathcal{E}^2\\
 &\ge c' t\int_{\Om_\varepsilon}u^2
\end{align*}
for all sufficiently small $\varepsilon>0$, with $c'>0$ independent of $\varepsilon$. The last inequality follows from \eqref{piececoeff}, since $t<1$ and both coefficients in parentheses are then bounded below by positive constants independent of $\varepsilon$.

We apply the variational principle \cite[Section~4]{Lau} to the three constraints in \eqref{piecemeans}. Choose real orthonormal Neumann eigenfunctions corresponding to $\mu_0,\ldots,\mu_3$. Their four-dimensional span contains a nonzero function satisfying these constraints. By the spectral expansion, its Rayleigh quotient is at most $\mu_3(\Om_\varepsilon)$, whence
$\mu_3(\Om_\varepsilon)\ge\lambda+c't$.

To normalize the volume to $3\omega_n$, we combine \eqref{caploss} with the inequality $(1-s)^{2/n}\ge1-s$ for $0\le s\le1$ to obtain
\[
 \left(\frac{|\Om_\varepsilon|}{3\omega_n}\right)^{2/n}\mu_3(\Om_\varepsilon)
 \ge (1-C\varepsilon^{n+1})(\lambda+c't)
 \ge \lambda+t(c'-C'\sqrt\varepsilon)>\lambda .
\]
Dilation by $(V/|\Om_\varepsilon|)^{1/n}$ gives a connected Lipschitz domain of volume $V$ with $\mu_3>(3\omega_n/V)^{2/n}\lambda$. Lemma~\ref{optimalballs} identifies the right-hand side with the maximum over all finite disjoint unions of balls of volume $V$.
\end{proof}

\section*{Statements and Declarations}

\subsection*{Funding}
The National Natural Science Foundation of China supported this work through grant 12501068. The Natural Science Foundation of Zhejiang Province provided support through grant LQN25A010001.

\subsection*{Competing interests}
The author declares no competing interests.

\subsection*{Data availability}
No datasets were generated or analyzed in this study.

\subsection*{AI assistance}
The author used ChatGPT (OpenAI) to revise the English prose and the \LaTeX{} source, organize the manuscript, and assist in developing and checking mathematical arguments, including the estimates in Sections~\ref{sec:gaussian} and~\ref{endfirst}.

\begingroup
\linespread{1.0}\selectfont
\setlength{\parskip}{0pt}

\endgroup

\begin{thebibliography}{99}
\setlength{\itemsep}{2pt}
\bibitem{AF}
P. R. S. Antunes and P. Freitas,
\href{https://doi.org/10.1007/s10957-011-9983-3}{\emph{Numerical optimization of low eigenvalues of the Dirichlet and Neumann Laplacians}},
J. Optim. Theory Appl. \textbf{154} (2012), no.~1, 235--257.
\bibitem{B26}
D. Bucur,
\href{https://doi.org/10.4171/9ECM/13}{\emph{A free boundary approach to spectral optimization problems: Extremal Neumann eigenvalues}},
in \emph{European Congress of Mathematics}, EMS Press, Berlin, 2026, 317--331.
\bibitem{BH}
D. Bucur and A. Henrot,
\href{https://doi.org/10.4310/ACTA.2019.v222.n2.a2}{\emph{Maximization of the second non-trivial Neumann eigenvalue}},
Acta Math. \textbf{222} (2019), 337--361.
\bibitem{BMO}
D. Bucur, E. Martinet and E. Oudet,
\href{https://doi.org/10.1007/s00205-023-01854-z}{\emph{Maximization of Neumann eigenvalues}},
Arch. Ration. Mech. Anal. \textbf{247} (2023), no.~2, Paper No.~19.
\bibitem{BF}
A. Burchard and M. Fortier,
\href{https://doi.org/10.1016/j.aim.2012.10.010}{\emph{Random polarizations}},
Adv. Math. \textbf{234} (2013), 550--573.
\bibitem{DS}
G. Dai and Y. Sun,
\emph{P\'olya's conjecture for Neumann eigenvalues of annuli},
preprint (2026), \href{https://arxiv.org/abs/2610.05146}{arXiv:2610.05146}.
\bibitem{F20}
N. Filonov,
\emph{On the P\'olya conjecture for the Neumann problem in tiling sets},
preprint (2020), \href{https://arxiv.org/abs/2006.10663}{arXiv:2006.10663}.
\bibitem{F25}
N. Filonov,
\href{https://doi.org/10.1002/cpa.22231}{\emph{On the P\'olya conjecture for the Neumann problem in planar convex domains}},
Comm. Pure Appl. Math. \textbf{78} (2025), 537--544.
\bibitem{FLPS}
N. Filonov, M. Levitin, I. Polterovich and D. A. Sher,
\href{https://doi.org/10.1007/s00222-023-01198-1}{\emph{P\'olya's conjecture for Euclidean balls}},
Invent. Math. \textbf{234} (2023), 129--169.
\bibitem{FLPS26}
N. Filonov, M. Levitin, I. Polterovich and D. A. Sher,
\emph{P\'olya's conjecture for higher-dimensional Neumann balls},
preprint (2026), \href{https://arxiv.org/abs/2607.29305}{arXiv:2607.29305}.
\bibitem{GJL}
Z. Gan, R. Jiang and F. Lin,
\href{https://doi.org/10.1007/s11425-025-2522-x}{\emph{The improved Berezin--Li--Yau inequality and Kr\"oger inequality and consequences}},
Sci. China Math. \textbf{69} (2026).
\bibitem{Haj}
P. Haj\l asz,
\href{https://sites.pitt.edu/~hajlasz/Notatki/jyv-98c.pdf}{\emph{Sobolev spaces, theory and applications}},
lecture notes, Summer School in Mathematics, Jyv\"askyl\"a, 1998.
\bibitem{HJLW}
X. He, R. Jiang, F. Lin and Z. Wang,
\emph{New qualitative and quantitative estimates for Neumann eigenvalues toward P\'olya's conjecture},
preprint (2026), \href{https://arxiv.org/abs/2610.19455}{arXiv:2610.19455}.
\bibitem{HW}
X. He and Z. Wang,
\href{https://doi.org/10.1093/imrn/rnag182}{\emph{P\'olya's conjecture for thin products}},
Int. Math. Res. Not. IMRN (2026), no.~16, rnag182.
\bibitem{Ke}
R. Kellner,
\href{https://doi.org/10.2307/2314181}{\emph{On a theorem of P\'olya}},
Amer. Math. Monthly \textbf{73} (1966), 856--858.
\bibitem{K}
P. Kr\"oger,
\href{https://doi.org/10.1016/0022-1236(92)90052-K}{\emph{Upper bounds for the Neumann eigenvalues on a bounded domain in Euclidean space}},
J. Funct. Anal. \textbf{106} (1992), 353--357.
\bibitem{LP}
P. D. Lamberti and L. Provenzano,
\href{https://lematematiche.dmi.unict.it/index.php/lematematiche/article/view/1959}{\emph{On trace theorems for Sobolev spaces}},
Le Matematiche \textbf{75} (2020), no.~1, 137--165. DOI \texttt{10.4418/2020.75.1.8}.
\bibitem{L}
A. Laptev,
\href{https://doi.org/10.1006/jfan.1997.3155}{\emph{Dirichlet and Neumann eigenvalue problems on domains in Euclidean spaces}},
J. Funct. Anal. \textbf{151} (1997), 531--545.
\bibitem{Lau}
R. S. Laugesen,
\href{https://doi.org/10.1090/conm/720/14521}{\emph{Spectral theory of partial differential equations}},
Contemp. Math. \textbf{720} (2018), 23--55.
\bibitem{LiB}
Y. Li,
\emph{P\'olya's conjecture for the Neumann eigenvalues on Euclidean balls},
preprint (2026), \href{https://arxiv.org/abs/2607.25958}{arXiv:2607.25958}.
\bibitem{LiS}
Y. Li,
\emph{P\'olya's conjecture for Neumann eigenvalues of spherical shells},
preprint (2026), \href{https://arxiv.org/abs/2610.31464}{arXiv:2610.31464}.
\bibitem{LL}
E. H. Lieb and M. Loss,
\emph{Analysis},
second ed., Graduate Studies in Mathematics, vol.~14, American Mathematical Society, Providence, RI, 2001.
\bibitem{DLMF}
National Institute of Standards and Technology,
\href{https://dlmf.nist.gov/}{\emph{NIST Digital Library of Mathematical Functions}}.
\bibitem{NS}
Yu. Netrusov and Yu. Safarov,
\href{https://doi.org/10.1007/s00220-004-1158-8}{\emph{Weyl asymptotic formula for the Laplacian on domains with rough boundaries}},
Comm. Math. Phys. \textbf{253} (2005), 481--509.
\bibitem{PRF}
G. Poliquin and G. Roy-Fortin,
\href{https://www.labmath.uqam.ca/~annales/volumes/36-1/PDF/169-178.pdf}{\emph{Wolf--Keller theorem for Neumann eigenvalues}},
Ann. Sci. Math. Qu\'ebec \textbf{36} (2012), no.~1, 169--178.
\bibitem{P54}
G. P\'olya,
\emph{Mathematics and Plausible Reasoning},
vols.~I and~II, Princeton University Press, Princeton, NJ, 1954.
\bibitem{P}
G. P\'olya,
\href{https://doi.org/10.1112/plms/s3-11.1.419}{\emph{On the eigenvalues of vibrating membranes}},
Proc. London Math. Soc. (3) \textbf{11} (1961), 419--433.
\bibitem{Safarov}
Yu. Safarov,
\emph{Lower bounds for the counting function of integral operators},
in \href{https://doi.org/10.1007/978-3-0348-0537-7}{\emph{Operator Theory, Pseudo-Differential Equations, and Mathematical Physics}},
Operator Theory: Advances and Applications, vol.~228, Springer, Basel, 2013, 343--354.
\bibitem{Si}
B. Simon,
\href{https://doi.org/10.1090/surv/120}{\emph{Trace Ideals and Their Applications}},
second ed., Mathematical Surveys and Monographs, vol.~120,
American Mathematical Society, Providence, RI, 2005.
\bibitem{SS}
E. M. Stein and R. Shakarchi,
\emph{Fourier Analysis: An Introduction},
Princeton Lectures in Analysis, vol.~1,
Princeton University Press, Princeton, NJ, 2003.
\bibitem{S}
G. Szeg\H{o},
\href{https://doi.org/10.1512/iumj.1954.3.53017}{\emph{Inequalities for certain eigenvalues of a membrane of given area}},
J. Rational Mech. Anal. \textbf{3} (1954), 343--356.
\bibitem{TW}
Q. Tang and Z. Wang,
\emph{Strict Neumann P\'olya inequality for simply connected planar Lipschitz domains},
preprint (2026), \href{https://arxiv.org/abs/2612.14211}{arXiv:2612.14211}.
\bibitem{W}
H. F. Weinberger,
\href{https://doi.org/10.1512/iumj.1956.5.55021}{\emph{An isoperimetric inequality for the $N$-dimensional free membrane problem}},
J. Rational Mech. Anal. \textbf{5} (1956), 633--636.
\end{thebibliography}
\end{document}